\documentclass[12pt,reqno]{amsart}

\DeclareMathAlphabet{\mathbi}{OML}{cmm}{b}{it}
\DeclareMathAlphabet{\mathsb}{OT1}{cmss}{bx}{n}
\DeclareMathAlphabet{\mathsi}{T1}{cmss}{m}{it}

\numberwithin{equation}{section}
\numberwithin{figure}{section}
\numberwithin{table}{section}

{
  \theoremstyle{plain}
  \newtheorem{theorem}{Theorem}[section]
  \newtheorem{proposition}[theorem]{Proposition}
  \newtheorem{corollary}[theorem]{Corollary}
  \newtheorem{lemma}[theorem]{Lemma}
}

{
  \theoremstyle{definition}
  \newtheorem{definition}[theorem]{Definition}

  \newtheorem{assumption}[theorem]{Assumption}

}

{
  \theoremstyle{remark}
  \newtheorem*{remark}{Remark}
}

\newcommand{\eg}{\emph{e.g.},\ }

\newcommand{\ie}{\emph{i.e.},\ }
\newcommand{\viz}{\emph{viz.},\ }
\newcommand{\vs}{\emph{vs.}~}

\DeclareMathOperator{\dev}{dev}
\DeclareMathOperator{\diag}{diag}

\DeclareMathOperator{\sgn}{sgn}

\DeclareMathOperator{\tr}{tr}

\newcommand{\abs}[1]{\left\lvert#1\right\rvert}

\newcommand{\darkcirc}[1]{%
  \ooalign{$#1\circ$\cr\kern0.02em$#1\circ$}%
}

\newcommand{\decr}{\text{\raisebox{.6mm}{\scalebox{.6}{\,$\searrow$\ }}}}
\newcommand{\half}{{\tfrac{1}{2}}}
\newcommand{\incr}{\text{\raisebox{.7mm}{\scalebox{.6}{\,$\nearrow$\,}}}}

\newcommand{\Nset}{\mathbb{N}}

\newcommand{\Rset}{\mathbb{R}}

\newcommand{\mA}{\mathcal{A}}

\newcommand{\mD}{\mathcal{D}}

\newcommand{\mF}{\mathcal{F}}

\newcommand{\mH}{\mathcal{H}}
\newcommand{\mI}{\mathcal{I}}

\newcommand{\mM}{\mathcal{M}}
\newcommand{\mN}{\mathcal{N}}
\newcommand{\mO}{\mathcal{O}}
\newcommand{\mP}{\mathcal{P}}

\newcommand{\mS}{\mathcal{S}}

\newcommand{\mU}{\mathcal{U}}
\newcommand{\mV}{\mathcal{V}}

\newsavebox{\boxedblockbox}

\PassOptionsToPackage{dvipsnames}{xcolor}

\usepackage{amssymb}
\usepackage{amsxtra}
\usepackage[rightbars,xcolor]{changebar}
\usepackage{fancyhdr}
\usepackage{graphicx}
\usepackage{hyperref}
\usepackage{lineno}
\usepackage{mathrsfs}
\usepackage{mathtools}
\usepackage{subcaption}

\cbcolor{green}

\hypersetup{
	colorlinks=true,
	plainpages=false,
	hypertexnames=true
}

\newcommand{\Ubar}{{\overline{U}}}

\newcommand{\Aessim}{A_\mathrm{ess\,im}}

\newcommand{\scB}{\mathscr{B}}
\newcommand{\scF}{\mathscr{F}}
\newcommand{\scU}{\mathscr{U}}

\newcommand{\toarrow}[1]{\mathrel{\xrightarrow{\;\;#1\;\;}}}

\usepackage{tikz}
\usepackage{tikz-cd}

\begin{document}

\title[Exotic Shock Waves]{%
  Exotic Shock Waves
}

\author[Plohr]{Bradley J. Plohr}
\address{%
  Los Alamos, NM 87544
}
\email{bradley.j.plohr@gmail.com}

\author[Schecter]{Stephen Schecter}
\address{%
  Mathematics Department \\
  North Carolina State University \\
  Raleigh, NC 27695
}
\email{schecter@ncsu.edu}

\author[Marchesin]{Dan Marchesin}
\address{%
  Instituto de Matem\'atica Pura e Aplicada \\
  Estrada Dona Castorina 110 \\
  22460 Rio de Janeiro, RJ, Brazil
}
\email{marchesi@impa.br}

\date{\today}



\begin{abstract}
  We construct a self-similar $L^\infty$ solution
  of a 2-component system of conservation laws,
  equipped with a parabolic viscosity matrix,
  that contains an infinite sequence of under-compressive shock waves
  with speeds that increase to a finite limit $s_\star$
  and with saddle-to-saddle traveling-wave orbits whose union
  spirals toward a heteroclinic cycle joining three equilibria.
  This solution has an ``exotic'' discontinuity at $s_\star$
  in that there are three accumulation states on its left side
  along with a single limiting state on its right side,
  and it has unbounded total variation in every neighborhood of $s_\star$.
\end{abstract}

\maketitle

\section{Introduction}
\label{sec:Introduction}

\begin{figure}[!ht]
  \centering
  \includegraphics[width=.45\textwidth]{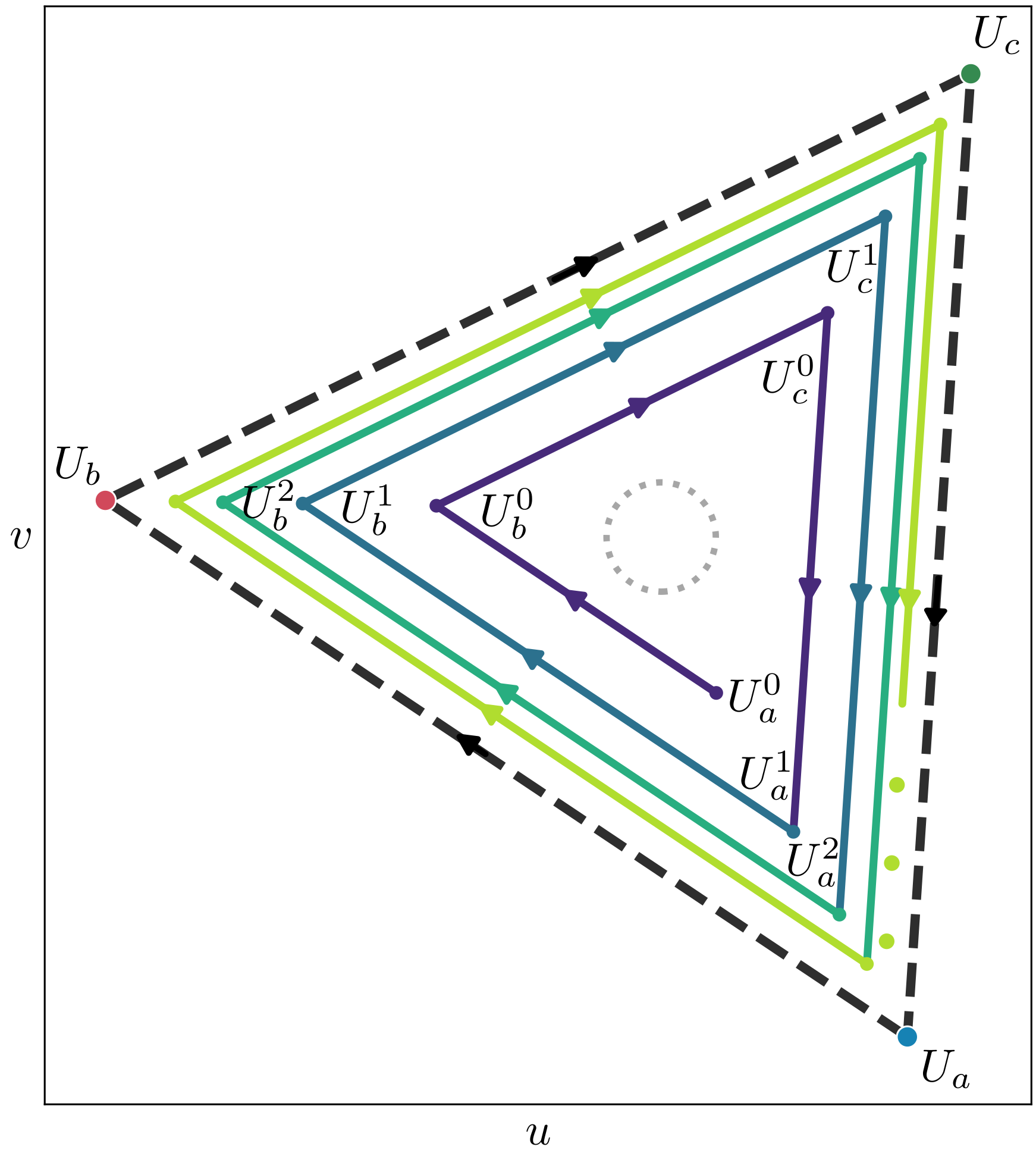}
  \caption{
    Depiction in state space
    of a solution $U$ containing an exotic discontinuity.
    The solution contains an infinite sequence of triples
    of under-compressive shock waves
    $\{ U_a^n \toarrow{s^n_0} U_b^n \toarrow{s^n_1} U_c^n
    \toarrow{s^n_2} U_a^{n+1} \}_{n=0}^\infty$
    with the straight connecting orbits shown.
    The resulting triples of orbits converge
    to a heteroclinic cycle with speed $s_\star$
    joining states $U_a$, $U_b$, and $U_c$.
    The solution has a discontinuity at $s_\star$
    with these accumulation states on the left.
  }
  \label{fig:u_v}
\end{figure}

A pair of conservation laws can have a solution,
depicted in
Fig.~\ref{fig:u_v},
containing a discontinuity that is not a jump discontinuity.

We consider a two-component \emph{system of conservation laws}
\begin{equation}
  U_t + F(U)_x = 0
  \label{eq:conslaw}
\end{equation}
governing a function of $x \in \Rset$ and $t > 0$
taking values in \emph{state space} $\Rset^2$.
We focus on weak solutions of system~\eqref{eq:conslaw}
that are \emph{self-similar}
(functions solely of the \emph{speed variable} $\xi := x/t$)
and essentially bounded ($L^\infty$).
A self-similar function $U \in L^\infty(\Rset; \Rset^2)$
is a \emph{weak solution} of system~\eqref{eq:conslaw}
if it satisfies
\begin{equation}
  -\xi\,\frac{d}{d\xi} U(\xi) + \frac{d}{d\xi} F\bigl(U(\xi)\bigr) = 0
\end{equation}
in the sense of distributions.
This equation is equivalent to
\begin{equation}
  \frac{d}{d\xi} \left[-\xi\,U(\xi) + F\bigl(U(\xi)\bigr)
  + \int_{\xi_0}^\xi U(\xi')\,d\xi'\right] = 0
  \label{eq:Dafermos}
\end{equation}
for any fixed $\xi_0$,
so that $U$ is a weak solution if and only if
the \emph{Dafermos function} $\mD$ in brackets is essentially
constant~\cite{Daf26}.

A discontinuity in $U$ at speed $s$ is a \emph{jump discontinuity}
when $U$ has distinct one-sided limits
$U^-$ as $\xi \incr s$ and $U^+$ as $\xi \decr s$.
This kind of discontinuity can appear in a weak solution
only if the one-sided limits of $\mD$ at $s$ agree,
\ie the \emph{Rankine--Hugoniot condition}
\begin{equation}
  -s\,(U^+ - U^-) + F(U^+) - F(U^-) = 0
  \label{eq:RH}
\end{equation}
holds.
Furthermore,
we impose a suitable \emph{shock admissibility criterion}
to exclude nonphysical jumps.
Under a sufficient regularity hypothesis (\eg $U$ has bounded variation),
all discontinuities are jumps.

In this paper,
we show that an $L^\infty$ weak solution
can have a different kind of discontinuity
for which a one-sided limit fails to exist.
Instead,
there are multiple accumulation states.

The present paper is a companion to Ref.~\cite{PloSchMar26a},
which treats $L^\infty$ discontinuities
by developing a measure-theoretic generalization of
the topological concept of accumulation set (\ie cluster set).
For $U \in L^\infty(\Rset; \Rset^2)$ and $\xi \in \Rset$,
the \emph{left essential-image accumulation set}
$\Aessim^-(U, \xi)$ consists of all states $V \in \Rset^2$ such that,
for every $\epsilon > 0$ and every open neighborhood $\mN$ of $V$,
the Lebesgue measure of $(\xi - \epsilon, \xi) \cap U^{-1}[\mN]$ is positive.
The right essential-image accumulation set $\Aessim^+(U, \xi)$ is defined
analogously using the interval $(\xi, \xi + \epsilon)$.
Each of these sets is nonempty and compact~\cite[Sec.~4.1]{PloSchMar26a},
and if $U(\xi)$ has the one-sided limit $U^\pm$ at $\xi = s$,
then $\Aessim^\pm(U, s)$ is the singleton set $\{\,U^\pm\,\}$.
However, $\Aessim^-(U, s)$ and $\Aessim^+(U, s)$
can contain more than one element.

We say that $\xi$ is a point of \emph{essential-image continuity} for $U$
if the accumulation sets have the same unique state:
\begin{equation}
  \Aessim^-(U, \xi) = \{\,V\,\} = \Aessim^+(U, \xi).
\end{equation}
Otherwise, $U$ has an \emph{essential-image discontinuity},
which is classified as a \emph{jump}
when the accumulation sets have unique states that differ,
\ie
\begin{equation}
  \Aessim^-(U, \xi) = \{\,U^-\,\} \ne \{\,U^+\,\} = \Aessim^+(U, \xi),
\end{equation}
and as \emph{exotic} when either accumulation set contains more than
one element.
We require that jumps satisfy a shock admissibility criterion,
but we do not define an admissibility criterion for exotic discontinuities.

Essential-image accumulation sets have the following properties.
\begin{itemize}
  \item If every point of an open interval $J \subseteq \Rset$
    is a point of essential-image continuity,
    and $V : J \to \Rset^2$ is defined by
    \begin{equation}
      \Aessim^-(U, \xi) = \{\, V(\xi) \,\} = \Aessim^+(U, \xi)
    \end{equation}
    for $\xi \in J$,
    then $V$ is continuous and $U(\xi) = V(\xi)$
    for a.e.\ $\xi \in J$~\cite[Lemma 4.3]{PloSchMar26a}.
  \item If $U$ is a weak solution and $\xi = s$ is an essential-image
    discontinuity,
    then for every $U^- \in \Aessim^-(U, s)$ and $U^+ \in \Aessim^+(U, s)$,
    the Rankine--Hugoniot condition holds
    for $U^-$, $U^+$, and $s$ \cite[Prop. 7.1]{PloSchMar26a}.
\end{itemize}
In addition,
Lemma~\ref{lem:RH_gluing}
below shows that
if (a)~the Dafermos function of $U$ is essentially constant
in each of the intervals $(-\infty, s)$ and $(s, \infty)$
and (b)~the Rankine--Hugoniot condition holds for some
$U^- \in \Aessim^-(U, s)$ and $U^+ \in \Aessim^+(U, s)$,
then $U$ is a weak solution.

In Ref.~\cite{PloSchMar26a},
we demonstrate that if
the essential image of a self-similar $L^\infty$ weak solution
is contained in the strictly hyperbolic region and the solution
has finitely many essential-image discontinuities,
then these discontinuities are all jumps;
in fact,
the solution has the classical form with finitely many
rarefaction waves, jump discontinuities, and constant states.
However,
when there are infinitely many essential-image discontinuities,
there does not exist, as far as we know,
general understanding of the nature of the solution,
or even a collection of examples.
In the present paper,
we contribute to this subject
by constructing an $L^\infty$ weak solution
containing an infinite sequence of admissible jump discontinuities
that accumulate at an exotic discontinuity.

We require each jump discontinuity in a weak solution
to satisfy a \emph{traveling wave admissibility condition}.
This condition regards system~\eqref{eq:conslaw}
as the limit of the system
\begin{equation}
  U_t + F(U)_x = \varepsilon \left(B\,U_x\right)_x
  \label{eq:parabolic_in_intro}
\end{equation}
as $\varepsilon \decr 0$,
where $B$ is a specified \emph{viscosity matrix}.
A \emph{traveling wave} is a solution of
system~\eqref{eq:parabolic_in_intro}
that depends solely on $\zeta := (x - s\,t)/\varepsilon$,
\ie a solution $\mU$ of the autonomous system of ordinary
differential equations
\begin{equation}
  B\,\mU_\zeta = -s\,\mU + F(\mU) - \mF
  \label{eq:ODE}
\end{equation}
parametrized by $s$ and a constant vector $\mF \in \Rset^2$
called the \emph{moving frame flux}.
A jump discontinuity with speed $s$ is \emph{admissible} if,
for some $\mF$,
the states $U^-$ and $U^+$ are equilibria
for Eq.~\eqref{eq:ODE}
and an orbit leads from $U^-$ to $U^+$.
In the familiar classical case,
one of $U^-$ and $U^+$ is a node and the other is a saddle point.
In contrast,
if both $U^-$ and $U^+$ are saddle points,
the jump discontinuity is an \emph{under-compressive shock wave}.
A saddle-to-saddle connection,
or \emph{heteroclinic orbit},
is simultaneously an unstable separatrix for $U^-$
and a stable separatrix for $U^+$;
its existence typically imposes one scalar condition on
the three-parameter family of systems~\eqref{eq:ODE}.

We investigate a self-similar $L^\infty$ weak solution
containing an exotic discontinuity
with three accumulation states on the left, $U_a$, $U_b$, and $U_c$.
These states are equilibria for system~\eqref{eq:ODE}
with $s = s_\star$ and $\mF = \mF_\star$.
Heteroclinic orbits lead from $U_a$ to $U_b$,
from $U_b$ to $U_c$, and from $U_c$ to $U_a$.
Existence of such a \emph{heteroclinic cycle}
imposes three scalar conditions on the
three-parameter family of systems~\eqref{eq:ODE}.
Such a cycle can be the limit of
an infinite sequence of under-compressive shock waves
whose connecting orbits form a converging spiral.
For this weak solution,
every open interval $(s_\star - \epsilon, s_\star)$ on the $\xi$-axis
contains three subsets of positive measure
on which the solution takes values arbitrarily close
to $U_a$, $U_b$, or $U_c$, respectively,
so that $s_\star$ is an exotic essential-image discontinuity.

We construct such solutions for a family of
equations~\eqref{eq:parabolic_in_intro},
for which the components of the flux function $F$
are quadratic polynomials in the components of $U$.

\begin{theorem}
  \label{th:main}
  There exists a nonempty open subset of
  the parameter space for quadratic models $(F, B)$
  in which $B$ is parabolic
  and there exists a bounded self-similar weak solution $U$
  of system~\eqref{eq:conslaw},
  with essential image contained in the strictly hyperbolic region,
  having the following properties.
  \begin{itemize}
    \item There are three distinct strictly hyperbolic states
      $U_a$, $U_b$, and $U_c$ that are
      the vertices of a heteroclinic cycle with speed $s_\star$.
    \item An infinite sequence of under-compressive shock waves
      has speeds increasing to $s_\star$.
    \item Grouping successive connecting orbits into triples,
      the closures of these triples of orbits converge
      in Hausdorff distance to the closure of the heteroclinic cycle.
    \item The essential-image accumulation sets at $s_\star$ are
      \begin{equation}
        \Aessim^-(U, s_\star) = \{\,U_a, U_b, U_c\,\}
        \quad \text{and} \quad
        \Aessim^+(U, s_\star) = \{\,U_a\,\}.
      \end{equation}
  \end{itemize}
  In particular, $U$ has an exotic discontinuity at $s_\star$
  and infinite total variation in every neighborhood of $s_\star$.
\end{theorem}

In outline, the paper is organized as follows.
Section~\ref{sec:Solution_structure}
describes, in more detail, the structure of the weak solution
containing an exotic discontinuity that we shall construct.
In Sec.~\ref{sec:Rankine--Hugoniot_condition_for_quadratic_models},
we develop tools for solving the Rankine--Hugoniot equations
for quadratic models.
Section~\ref{sec:Traveling_wave_admissibility_criterion}
reviews the traveling-wave admissibility criterion
and characterizes straight connecting orbits.
In Sec.~\ref{sec:Heteroclinic_cycle},
we establish conditions for the existence
of heteroclinic cycles with straight connecting orbits in quadratic models.
Section~\ref{sec:Sequence_of_under-compressive_shock_waves}
derives conditions for the existence of convergent shock sequences
and constructs the resulting weak solutions
with exotic discontinuities when these conditions are satisfied.
In Sec.~\ref{sec:Models_with_heteroclinic_cycles},
we specialize the preceding results
to quadratic models in a normal form.
Section~\ref{sec:Perturbation_from_the_identity_viscosity_matrix}
perturbs from such a model equipped with the identity viscosity matrix,
finding a nonempty open subset of the parameter space for
quadratic flux functions $F$ and viscosity matrices $B$
in which the hypotheses for constructing the shock sequence hold,
thereby proving Theorem~\ref{th:main}.
Finally, Sec.~\ref{sec:Conclusion}
discusses the implications of these results.

\section{Solution structure}
\label{sec:Solution_structure}

A simple type of self-similar $L^\infty$ weak solution takes the form
\begin{equation}
  U(\xi) :=
  \begin{cases}
    U^- & \text{if $\xi < s$,} \\
    U^+ & \text{if $\xi > s$,}
  \end{cases}
  \label{eq:jump}
\end{equation}
where $U^- \in \Rset^2$ is the \emph{left state},
$U^+ \in \Rset^2$ is the \emph{right state},
$s \in \Rset$ is the \emph{propagation speed},
and $U^+ \ne U^-$.
A function of this form is a weak solution
if and only if it is an \emph{R-H jump},
\ie the Rankine--Hugoniot condition~\eqref{eq:RH}
holds.
We use the notation $U^- \toarrow{s} U^+$ to denote an R-H jump.
Because $U^+ - U^- \ne 0$,
Eq.~\eqref{eq:RH}
uniquely determines the propagation speed,
so we sometimes omit $s$.

\begin{figure}[!ht]
  \centering
  \includegraphics[width=\textwidth]{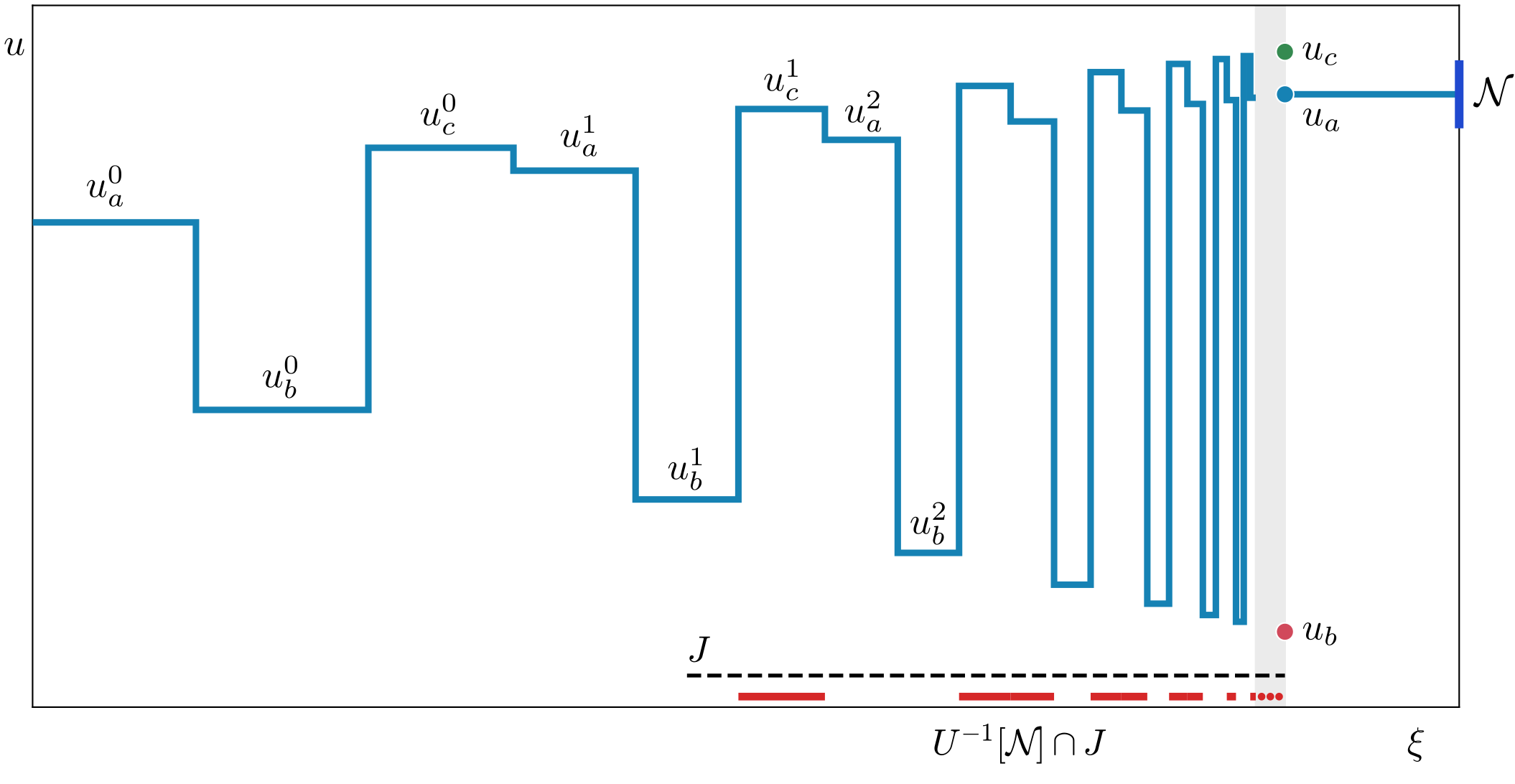}
  \caption{
    Plot of $u$ \vs $\xi$ for
    a solution $U = (u, v)^T$ containing an exotic discontinuity.
    The plateau values of $u$ are
    $u^n_a$, $u^n_b$, $u^n_c$, $u^{n+1}_a$
    while the jumps occur at speeds
    $s^n_0 < s^n_1 < s^n_2 < s^{n+1}_0$
    for nonnegative integers $n$.
    (The speed of the exotic discontinuity is $s_\star = 5$.)
    The shaded region contains the omitted infinite tail of the shock sequence.
    The neighborhood $\mN$ and the interval $J := (s_\star - \epsilon, s_\star)$
    illustrate the kinds of sets that occur in the definition of
    $\Aessim^-(U, s_\star)$.
    Consequently,
    $\Aessim^-(U, s_\star) = \{\,U_a, U_b, U_c\,\}$,
    whereas $\Aessim^+(U, s_\star) = \{\,U_a\,\}$.
  }
  \label{fig:u_xi}
\end{figure}

The kind of $L^\infty$ weak solution we construct
contains an infinite sequence of admissible R-H jumps
and a limiting exotic discontinuity,
which we label as follows:
\begin{equation}
  \begin{tikzcd}[column sep=large, row sep=large]
    U_c^0
    \arrow[ddr, "s_2^0"']
    &
    U_c^1
    \arrow[ddr, "s_2^1"']
    &
    U_c^2
    \arrow[ddr, end anchor=north west]
    &
    \hspace{10pt}\cdots
    \arrow[r, shorten <=6pt, shorten >=6pt]
    &
    U_c
    \arrow[dd, bend left=35, "s_\star"]
    \\
    U_b^0
    \arrow[u, "s_1^0"]
    &
    U_b^1
    \arrow[u, "s_1^1"]
    &
    U_b^2
    \arrow[u, "s_1^2"]
    &
    \hspace{10pt}\cdots
    \arrow[r, shorten <=6pt, shorten >=6pt]
    &
    U_b
    \arrow[u, "s_\star"]
    \\
    U_a^0
    \arrow[u, "s_0^0"]
    &
    U_a^1
    \arrow[u, "s_0^1"]
    &
    U_a^2
    \arrow[u, "s_0^2"]
    &
    \hspace{10pt}\cdots
    \arrow[r, shorten <=6pt, shorten >=6pt]
    &
    U_a
    \arrow[u, "s_\star"]
  \end{tikzcd}
  \label{eq:jump_sequence}
\end{equation}
As $n \to \infty$,
$U^n_a \to U_a$,
$U^n_b \to U_b$,
and $U^n_c \to U_c$,
and the shock speed sequences,
which are ordered so that $s_0^n < s_1^n < s_2^n < s_0^{n+1}$,
tend to a common limit $s_\star$.
Figures~\ref{fig:u_v}
and~\ref{fig:u_xi}
also depict this solution.

We require every R-H jump $U^- \toarrow{s} U^+$ to be admissible
according to the traveling wave admissibility criterion
for a specific viscosity matrix $B$.
As $U^-$ and $U^+$ are equilibria for system~\eqref{eq:ODE},
the moving frame flux $\mF$ is the common value $F(U^-) - s\,U^- =
F(U^+) - s\,U^+$.
An orbit must lead from $U^-$ to $U^+$.

For successive discontinuities,
such as $U_a^n \toarrow{s_0^n} U_b^n$ and $U_b^n \toarrow{s_1^n} U_c^n$,
the common state $U_b^n$ must have one stable eigenvalue when $s = s_0^n$
and one unstable eigenvalue when $s = s_1^n$.
To accommodate this requirement,
we take $U_b^n$ to be a saddle equilibrium
for both $s_0^n$ and $s_1^n$.
Similarly, we take $U_a^n$ and $U_c^n$ to be saddle equilibria.
For this reason,
we use under-compressive shock waves
as the admissible R-H jumps in the solution.
Suitable quadratic models have a 2-dimensional family
of under-compressive shock waves for which the orbits are straight;
we employ them to construct the exotic discontinuity.

\section{Rankine--Hugoniot condition for quadratic models}
\label{sec:Rankine--Hugoniot_condition_for_quadratic_models}

The Rankine--Hugoniot condition~\eqref{eq:RH}
for a 2-component system represents two implicit equations relating
five variables.
Its solution set can be embodied in a 3-dimensional manifold,
called the \emph{wave manifold}~\cite{IsaMarPal92}.
In the case of quadratic models,
the wave manifold is constructed explicitly using suitable
coordinates~\cite{IsaMarPlo90,MarPal94}.
The present work borrows some of these coordinates for R-H jumps:
the midpoint state $\Ubar$ and the inclination angle $\varphi$.
Written in these terms,
the Rankine--Hugoniot condition reduces to an eigenvalue problem
that constrains $\Ubar$ to lie along an affine line determined by $\varphi$
(except in degenerate cases).

Let $F$ be the flux function for a quadratic model.
Its associated \emph{characteristic matrix} $DF(U)$
is a $2 \times 2$ matrix taking the form
\begin{equation}
  DF(U) = \mA^c + \mA(U),
  \label{eq:characteristic_matrix}
\end{equation}
where $\mA^c := DF(0)$ is constant
and $\mA(U)$ depends linearly on $U$.
Since $DF$ is a derivative,
the bilinear map $(U, V) \mapsto \mA(U)\,V$ is symmetric.
In these terms,
\begin{equation}
  F(U) = \mA^c\,U + \half\,\mA(U)\,U.
  \label{eq:quadratic_flux}
\end{equation}
(An additive constant in $F$ is omitted
because it has no effect on the conservation law.)

The \emph{strictly hyperbolic region} of state space
is the set of states $U$ for which the discriminant
\begin{equation}
  \Delta(U) := [\tr DF(U)]^2 - 4\,\det DF(U)
\end{equation}
of $DF(U)$ is positive.
For a state $U$ in the strictly hyperbolic region,
$DF(U)$ has distinct real eigenvalues,
denoted $\lambda_1(U) < \lambda_2(U)$.

\subsection{Midpoint state}
If $U^-$, $U^+ \in \Rset^2$ are left and right states,
the corresponding \emph{midpoint state} $\Ubar \in \Rset^2$
and \emph{jump} $V \in \Rset^2$
are defined by
\begin{align}
  \Ubar &:= \half\,(U^- + U^+),
  \label{eq:Ubar} \\
  V &:= U^+ - U^-.
  \label{eq:V}
\end{align}
As $U^-$ and $U^+$ can be recovered from $\Ubar$ and $V$ through
\begin{equation}
  U^\pm = \Ubar \pm \half\,V,
  \label{eq:Upm}
\end{equation}
the linear map $(U^-, U^+) \mapsto \bigl(\,\Ubar, V\bigr)$
is a bijection.

Expressed in terms of $\bigl(\,\Ubar, V, s\bigr)$,
the Rankine--Hugoniot condition takes the following form.

\begin{proposition}
  \label{prop:midpoint}
  Suppose that $\bigl(\,\Ubar, V) \in \Rset^2 \times \Rset^2$ and $V \ne 0$;
  define $U^\pm := \Ubar \pm \half\,V$.
  Then $U^- \toarrow{s} U^+$ satisfies
  the Rankine--Hugoniot condition~\eqref{eq:RH}
  if and only if
  \begin{equation}
    DF\bigl(\,\Ubar\,\bigr)\,V = s\,V.
    \label{eq:eigenvector_form}
  \end{equation}
\end{proposition}

\begin{proof}
  Because $F\bigl(\,\Ubar\,\bigr)$ is quadratic in $\Ubar$,
  \begin{equation}
    \frac{d}{d z} F\bigl(\,\Ubar + z\,V)
    = \mA^c\,V + \mA\bigl(\,\Ubar + z\,V\bigr)\,V
    = DF\bigl(\,\Ubar\,\bigr)\,V + z\,\mA(V)\,V.
  \end{equation}
  Integrating with respect to $z$ from $-1/2$ to $1/2$ yields
  the midpoint rule:
  \begin{equation}
    F(U^+) - F(U^-) = DF\bigl(\,\Ubar\,\bigr)\,(U^+ - U^-).
  \end{equation}
  Therefore, Eq.~\eqref{eq:RH}
  is equivalent to Eq.~\eqref{eq:eigenvector_form}.
\end{proof}

\subsection{Inclination angle}
As Eq.~\eqref{eq:eigenvector_form}
is unchanged if $V$ is multiplied by a nonzero factor,
the Rankine--Hugoniot condition
can be expressed in terms of the direction of $V$.
Let us adopt the notation
\begin{equation}
  \text{$r(\varphi) :=
    \begin{pmatrix} \cos\varphi \\ \sin\varphi
    \end{pmatrix}$, \qquad
    $\ell(\varphi) :=
    \begin{pmatrix} -\sin\varphi & \cos\varphi
    \end{pmatrix}$, \qquad
    $\mO(\varphi) :=
    \begin{pmatrix}
      \cos\varphi & -\sin\varphi \\
      \sin\varphi & \cos\varphi
  \end{pmatrix}$}
  \label{eq:hoopy_doopy_trig}
\end{equation}
for $\varphi \in \Rset$.
Note that $\mO = (r, r_\varphi)$.
Then $V \in \Rset^2$ can be written
\begin{equation}
  V = \rho\,r(\varphi)
  \label{eq:V=rho_r}
\end{equation}
for some $\rho \in \Rset$ and $\varphi \in \Rset$,
which we call the \emph{gap}
and the \emph{inclination angle}, respectively.

\begin{remark}
  \label{rem:excluded_angle}
  The pair $(\rho, \varphi)$ is not unique;
  \eg $(-\rho, \varphi + \pi)$ works as well.
  For a particular context,
  we choose a suitable
  \emph{excluded angle} $\varphi_\mathrm{ex} \in [-\pi/2, \pi/2)$
  and require all angles to lie
  in the open interval $(\varphi_\mathrm{ex}, \varphi_\mathrm{ex} + \pi)$.
  A vector $V$ is called \emph{excluded} if
  \begin{equation}
    \ell(\varphi_\mathrm{ex})\,V = 0,
  \end{equation}
  meaning that either $V = 0$
  or $V$ is parallel to $r(\varphi_\mathrm{ex})$.
  In particular, if $V$ is not excluded,
  then $\rho$ and $\varphi$ are uniquely determined.
\end{remark}

On the domain
\begin{equation}
  (\Rset \setminus \{0\})
  \times (\varphi_\mathrm{ex}, \varphi_\mathrm{ex} + \pi),
\end{equation}
the map $(\rho, \varphi) \mapsto V = \rho\,r(\varphi)$
is a diffeomorphism onto the set of vectors
$V \in \Rset^2$ such that
$\ell(\varphi_\mathrm{ex})\,V \ne 0$.
Thus,
$\bigl(\,\Ubar, \rho, \varphi\bigr)$
is in bijective correspondence with $(U^-, U^+)$
such that $\ell(\varphi_\mathrm{ex})\,(U^+ - U^-) \ne 0$ through
\begin{equation}
  U^\pm = \Ubar \pm \half\,\rho\,r(\varphi).
  \label{eq:Upm_rho}
\end{equation}

According to Prop.~\ref{prop:midpoint},
$\bigl(\,\Ubar, \rho, \varphi\bigr)$
is an R-H jump if and only if
$DF\bigl(\,\Ubar\,\bigr)\,r(\varphi) = s\,r(\varphi)$
for some $s \in \Rset$,
\ie
\begin{equation}
  \mO(\varphi)^{-1}\,DF\bigl(\,\Ubar\,\bigr)\,r(\varphi)
  =
  \begin{pmatrix} s \\ 0
  \end{pmatrix},
  \label{eq:O^-1_DF_r}
\end{equation}
which motivates the following definition.

\begin{definition}
  \label{def:flux_coefficient_functions}
  The \emph{speed and Hugoniot coefficient functions} are
  \begin{alignat}{2}
    \mS(\varphi) &:= r(\varphi)^T\,\mA\bigl(r(\varphi)\bigr),
    &\qquad \mS^c(\varphi) &:= r(\varphi)^T\,\mA^c\,r(\varphi), \\
    \mH(\varphi) &:= \ell(\varphi)\,\mA\bigl(r(\varphi)\bigr),
    &\qquad \mH^c(\varphi) &:= \ell(\varphi)\,\mA^c\,r(\varphi).
  \end{alignat}
\end{definition}

Here, $\mS(\varphi)$ and $\mH(\varphi)$ are row vectors
while $\mS^c(\varphi)$ and $\mH^c(\varphi)$ are scalars.
Because $\mA(U)\,V = \mA(V)\,U$,
\begin{equation}
  \mH(\varphi)\,\Ubar
  = \ell(\varphi)\,\mA\bigl(r(\varphi)\bigr)\,\Ubar
  = \ell(\varphi)\,\mA\bigl(\,\Ubar\,\bigr)\,r(\varphi).
\end{equation}
Similarly,
$\mS(\varphi)\,\Ubar = r(\varphi)^T\,\mA\bigl(\,\Ubar\,\bigr)\,r(\varphi)$.
By Eqs.~\eqref{eq:characteristic_matrix}
and~\eqref{eq:hoopy_doopy_trig},
\begin{equation}
  \begin{pmatrix}
    \mS(\varphi)\,\Ubar + \mS^c(\varphi) \\
    \mH(\varphi)\,\Ubar + \mH^c(\varphi)
  \end{pmatrix}
  = \mO(\varphi)^{-1}\,DF\bigl(\,\Ubar\,\bigr)\,r(\varphi).
  \label{eq:S_Ubar+S^c=s__H_Ubar+H^c=0}
\end{equation}

\begin{proposition}
  \label{prop:hoopy_doopy}
  Let $\Ubar \in \Rset^2$,
  $\rho \in \Rset \setminus \{0\}$,
  and $\varphi \in (\varphi_\mathrm{ex}, \varphi_\mathrm{ex} + \pi)$;
  define $U^\pm := \Ubar \pm \half\,\rho\,r(\varphi)$.
  Then $U^- \toarrow{} U^+$ is an R-H jump if and only if
  \begin{equation}
    \mH(\varphi)\,\Ubar + \mH^c(\varphi) = 0.
    \label{eq:hoopy_doopy_RH}
  \end{equation}
  In this case, the propagation speed is given by
  \begin{equation}
    s = \mS(\varphi)\,\Ubar + \mS^c(\varphi).
    \label{eq:hoopy_doopy_s}
  \end{equation}
\end{proposition}

Thus, R-H jumps for a quadratic model
have coordinates $\bigl(\,\Ubar, \rho, \varphi\bigr)$
subject to the single equation
$\mH(\varphi)\,\Ubar + \mH^c(\varphi) = 0$.
Given an inclination angle $\varphi$,
this equation constrains $\Ubar$ to lie along an affine line
and leaves $\rho$ arbitrary.
As we will see,
$r(\varphi)$ is transverse to this line
except when $\varphi$ is a root of a certain
homogeneous cubic polynomial in $(\cos\varphi,\,\sin\varphi)$.

The Hugoniot coefficient functions $\mH$ and $\mH^c$ are
homogeneous quadratic polynomials in $(\cos\varphi,\,\sin\varphi)$;
equivalently,
they are affine functions of
$\bigl(\cos(2\varphi),\,\sin(2\varphi)\bigr)$.
Therefore,
there exist a unique $3\times2$ constant matrix $\mM$
and a unique $3$-component constant column vector $\mM^c$ such that
\begin{equation}
  (\mH,\,\mH^c) = \bigl(1,\,\cos(2\varphi),\,\sin(2\varphi)\bigr)
  (\mM,\,\mM^c).
\end{equation}
The components of $\mM$ parametrize
the homogeneous quadratic part of the flux
(equivalently, $\mA$),
and those of $\mM^c$ parametrize
the deviator $\dev \mA^c := \mA^c - \half\,\tr(\mA^c)\,I$
of the constant matrix $\mA^c$.
We call $(\mM,\,\mM^c)$ the \emph{model parameter matrix}.

In the following, the determinant
\begin{equation}
  m := \det(\mM,\,\mM^c)
\end{equation}
occurs frequently.
We say that the flux model is \emph{inhomogeneous} if $m \ne 0$.
In particular,
inhomogeneity implies that $\mM$ has rank~2.

If $\mM$ has rank~2 and $m = 0$,
then there exists a unique constant displacement vector $U_\text{d}$
such that $\mM\,U_\text{d} + \mM^c = 0$.
For the system governing $U - U_\text{d}$,
the constant matrix $\mA^c + \mA(U_\text{d})$
is a scalar multiple of the identity.
A Galilean transformation removes this term,
so that the resulting flux components
can be taken to be homogeneous quadratic polynomials.

\begin{assumption}
  \label{assumption:inhomogeneous}
  The flux $F$ is inhomogeneous,
  \ie $m \ne 0$.
\end{assumption}

\subsection{Shock type}
\label{subsec:Shock_type}
When both end states are strictly hyperbolic,
the type of an R-H jump
depends on the signs of the characteristic speeds
relative to the propagation speed,
\viz
\begin{equation}
  \sgn[\lambda_1(U^-) - s], \quad
  \sgn[\lambda_2(U^-) - s], \quad
  \sgn[\lambda_1(U^+) - s], \quad
  \sgn[\lambda_2(U^+) - s].
  \label{eq:lambda_minus_s}
\end{equation}
These signs can be found from
the determinants and traces of the two matrices $-s\,I + DF(U^\pm)$,
or equivalently from
\begin{equation}
  \mO^{-1} \left[-s\,I + DF(U^\pm)\right] \mO
  = \mO^{-1} \left[-s\,I + DF\bigl(\,\Ubar\,\bigr)\right] \mO
  \pm \half\,\rho\,\mO^{-1}\,\mA(r)\,\mO.
  \label{eq:sonic_matrices_prelim}
\end{equation}

\begin{lemma}
  \label{lem:O^T[-s+DF]O}
  If $\mH\,\Ubar + \mH^c = 0$
  and $s = \mS\,\Ubar + \mS^c$, then
  \begin{equation}
    \mO^{-1}\,\left[-s\,I + DF\bigl(\,\Ubar\,\bigr)\right]\,\mO =
    \begin{pmatrix}
      0 & \mS_\varphi\,\Ubar + \mS^c_\varphi \\
      0 & \mH_\varphi\,\Ubar + \mH^c_\varphi
    \end{pmatrix}.
    \label{eq:O^T_[-s+DF]O}
  \end{equation}
\end{lemma}

\begin{proof}
  The first column of this matrix
  is $\mO^{-1}\left[-s\,I + DF\bigl(\,\Ubar\,\bigr)\right] r = 0$.
  Equation~\eqref{eq:S_Ubar+S^c=s__H_Ubar+H^c=0},
  differentiated with respect to $\varphi$,
  shows that
  \begin{equation}
    \begin{split}
      \begin{pmatrix}
        \mS_\varphi\,\Ubar + \mS^c_\varphi \\
        \mH_\varphi\,\Ubar + \mH^c_\varphi
      \end{pmatrix}
      &= \mO^{-1}\,DF\bigl(\,\Ubar\,\bigr)\,r_\varphi
      - \mO^{-1}\,\mO_\varphi\,\mO^{-1}\,DF\bigl(\,\Ubar\,\bigr)\,r \\
      &= \mO^{-1}\,DF\bigl(\,\Ubar\,\bigr)\,r_\varphi +
      \begin{pmatrix}
        \phantom{-\,}\mH\,\Ubar + \mH^c \\
        -(\mS\,\Ubar + \mS^c)
      \end{pmatrix}
    \end{split}
  \end{equation}
  because $\mO^{-1}\,\mO_\varphi =
  \begin{pmatrix} 0 & -1 \\ 1 & 0
  \end{pmatrix}$.
  Set $\mH\,\Ubar + \mH^c = 0$ and $\mS\,\Ubar + \mS^c = s$
  to find the second column of
  matrix~\eqref{eq:O^T_[-s+DF]O}.
\end{proof}

\begin{definition}
  \label{def:mu_nu_P}
  Define
  \begin{equation}
    \begin{pmatrix}
      \tilde{\mu} & \tilde{\nu} \\
      \mu & \nu
    \end{pmatrix}
    :=
    \begin{pmatrix}
      \mS \\
      \mH
    \end{pmatrix}\,\mO = \mO^{-1}\,\mA(r)\,\mO.
    \label{eq:mu_nu}
  \end{equation}
  Also define
  \begin{equation}
    \mP := \mu\,\tilde{\nu} - \nu\,\tilde{\mu}.
    \label{eq:mP}
  \end{equation}
\end{definition}

By the lemma and definition, Eq.~\eqref{eq:sonic_matrices_prelim}
can be written as follows.

\begin{proposition}
  \label{prop:O^T[-s+DF^pm]O}
  Let $\Ubar \in \Rset^2$,
  $\rho \in \Rset \setminus \{0\}$,
  and $\varphi \in (\varphi_\mathrm{ex}, \varphi_\mathrm{ex} + \pi)$;
  define $U^\pm := \Ubar \pm \half\,\rho\,r(\varphi)$.
  If $\mH\,\Ubar + \mH^c = 0$
  and $s = \mS\,\Ubar + \mS^c$, then
  \begin{equation}
    \mO^{-1}\,\left[-s\,I + DF\bigl(\,U^{\pm}\,\bigr)\right]\,\mO =
    \begin{pmatrix}
      0 & \mS_\varphi\,\Ubar + \mS^c_\varphi \\
      0 & \mH_\varphi\,\Ubar + \mH^c_\varphi
    \end{pmatrix}
    \pm \half\,\rho\,
    \begin{pmatrix}
      \tilde{\mu} & \tilde{\nu} \\
      \mu & \nu
    \end{pmatrix}.
    \label{eq:sonic_matrices}
  \end{equation}
\end{proposition}

\begin{definition}
  \label{def:inflection_function}
  Define the \emph{inflection coefficient functions} by
  \begin{equation}
    \mI(\varphi) := \tilde{\mu}\,\mH_\varphi - \mu\,\mS_\varphi
    \quad \text{and} \quad
    \mI^c(\varphi) := \tilde{\mu}\,\mH^c_\varphi - \mu\,\mS^c_\varphi.
  \end{equation}
\end{definition}

Calculating the determinants of the two sides of
Eq.~\eqref{eq:sonic_matrices}
produces formulas that determine the
signs~\eqref{eq:lambda_minus_s}.

\begin{corollary}
  \label{cor:det[-s+DF^pm]}
  If $\mH\,\Ubar + \mH^c = 0$
  and $s = \mS\,\Ubar + \mS^c$, then
  \begin{align}
    \det \left[-s\,I + DF\bigl(\,U^{\pm}\,\bigr)\right] &=
    - \tfrac{1}{4}\,\rho^2\,\mP
    \pm \half\,\rho\,(\mI\,\Ubar + \mI^c),
    \label{eq:det} \\
    \tr \left[-s\,I + DF\bigl(\,U^{\pm}\,\bigr)\right] &=
    \pm \half\,\rho\,(\tilde{\mu} + \nu)
    + \mH_\varphi\,\Ubar + \mH^c_\varphi.
    \label{eq:tr}
  \end{align}
\end{corollary}

\section{Traveling wave admissibility criterion}
\label{sec:Traveling_wave_admissibility_criterion}

Consider the system
\begin{equation}
  U_t + F(U)_x = \varepsilon \left(B\,U_x\right)_x
  \label{eq:parabolic}
\end{equation}
in the limit as $\varepsilon \decr 0$.

\begin{assumption}
  \label{assumption:viscosity_matrix}
  The viscosity matrix $B$ is \emph{parabolic},
  \ie its eigenvalues have positive real parts.
  In particular, $B$ is invertible and $\det B > 0$.
\end{assumption}

\subsection{Traveling waves}
A \emph{traveling wave} for system~\eqref{eq:parabolic}
is a solution of the form
\begin{equation}
  U(x, t) = \mU\bigl((x - s\,t)/\varepsilon\bigr).
  \label{eq:traveling_wave}
\end{equation}
In terms of the variable $\zeta := (x - s\,t)/\varepsilon$,
the system~\eqref{eq:parabolic} requires $\mU$ to satisfy
the system of autonomous ordinary differential equations
\begin{equation}
  \mU_\zeta = B^{-1} \left[F(\mU) - s\,\mU - \mF\right]
  \label{eq:traveling_wave_system}
\end{equation}
for some constant vector $\mF \in \Rset^2$.
The traveling wave~\eqref{eq:traveling_wave}
approaches the discontinuity~\eqref{eq:jump}
as $\varepsilon \decr 0$ provided
\begin{equation}
  \text{$\mU(\zeta) \to U^\pm$ as $\zeta \to \pm \infty$,}
\end{equation}
\ie $U^-$ and $U^+$ are equilibria for
system~\eqref{eq:traveling_wave_system}
and $\mU$ is an orbit connecting $U^-$ to $U^+$.
Necessarily,
\begin{equation}
  F(U^-) - s\,U^- = \mF = F(U^+) -s\,U^+,
  \label{eq:mF}
\end{equation}
so that $U^-$, $U^+$, and $s$ satisfy
the Rankine--Hugoniot condition~\eqref{eq:RH}.
An R-H jump is deemed to be \emph{admissible}
if such a \emph{connecting orbit} exists.

\subsection{Equilibrium type}
\label{subsec:Equilibrium_type}
Suppose that $U_e \in \Rset^2$ is an equilibrium
for system~\eqref{eq:traveling_wave_system}.
The Jacobian matrix of this system at $U_e$ is
\begin{equation}
  J_e := B^{-1} \left[DF(U_e) - s\,I\right].
\end{equation}

The equilibrium $U_e$ is a \emph{saddle point} if $\det J_e < 0$,
or equivalently $\det \left[DF(U_e) - s\,I\right] < 0$
(as $\det B > 0$ because $B$ is parabolic).
In this case,
$DF(U_e)$ necessarily has real and distinct eigenvalues
$\lambda_1(U_e) < \lambda_2(U_e)$
\ie the state $U_e$ lies in
the strictly hyperbolic region of state space.
Also,
\begin{equation}
  \lambda_1(U_e) < s < \lambda_2(U_e).
\end{equation}

When an R-H jump is admissible,
$U^-$ and $U^+$ are equilibria
for system~\eqref{eq:traveling_wave_system}.
We say that an admissible R-H jump
is an \emph{under-compressive shock wave}
if both $U^-$ and $U^+$ are saddle point equilibria.
By formula~\eqref{eq:det}
in Cor.~\ref{cor:det[-s+DF^pm]},
$- \half\,\abs{\rho}\,\mP \pm \sgn(\rho)\,(\mI\,\Ubar + \mI^c) < 0$,
which implies the following characterization of this situation.

\begin{proposition}
  \label{prop:both_saddles}
  Let $\Ubar \in \Rset^2$,
  $\rho \in \Rset \setminus \{0\}$,
  and $\varphi \in (\varphi_\mathrm{ex}, \varphi_\mathrm{ex} + \pi)$;
  define $U^\pm := \Ubar \pm \half\,\rho\,r(\varphi)$.
  If $\mH\,\Ubar + \mH^c = 0$
  and $s = \mS\,\Ubar + \mS^c$, then
  $U^-$ and $U^+$ are both saddle point equilibria
  if and only if
  \begin{equation}
    \half\,\abs{\rho}\,\mP > \abs{\mI\,\Ubar + \mI^c}.
  \end{equation}
\end{proposition}

In particular, $\mP(\varphi)$ is necessarily positive.
Following Ref.~\cite{WenPlo07},
we adopt the following terminology.

\begin{definition}
  \label{def:active}
  A viscosity angle $\varphi$ is called \emph{active} if $\mP(\varphi) > 0$.
\end{definition}

\subsection{Straight connecting orbits}
Each jump discontinuity we use to construct
the example exotic discontinuity
has the special property that
its connecting orbit lies along a line~\cite{IsaMarPlo90,CanPlo95,WenPlo07}.
In this subsection,
we derive the conditions for having straight connecting orbits,
expressed in terms of the jump $V$.
In the next subsection,
we reduce these conditions to a cubic equation
for the tangent of the inclination angle.

\begin{proposition}
  \label{prop:straight}
  Suppose that $\bigl(\,\Ubar, V) \in \Rset^2 \times \Rset^2$ and $V \ne 0$;
  define $U^\pm := \Ubar \pm \half\,V$.
  If $U^- \toarrow{} U^+$ is an R-H jump,
  the open line segment leading from $U^-$ to $U^+$
  is an orbit if and only if
  there exists $\tau \in \Rset$ such that
  \begin{equation}
    \tfrac{1}{2}\,B^{-1}\,\mA(V)\,V = \tau\,V
    \label{eq:straight}
  \end{equation}
  and
  \begin{equation}
    \tau < 0.
  \end{equation}
  In this case, $\tau$ satisfies
  \begin{equation}
    B^{-1} \left[DF(U^{\pm}) - s\,I\right] V = \pm\tau\,V.
    \label{eq:eigenvector_relation}
  \end{equation}
\end{proposition}

\begin{proof}
  A curve $\zeta \mapsto \mU(\zeta) \in \Rset^2$
  traces the open line segment from $U^-$ to $U^+$
  if and only if it takes the form
  \begin{equation}
    \mU(\zeta) = \Ubar + \half\,w(\zeta)\,V
    \label{eq:Ansatz}
  \end{equation}
  and $\zeta \mapsto w(\zeta)$ traces the open interval from $-1$ to $1$.
  Such a curve $\mU$ is an orbit for
  \begin{equation}
    \mU_\zeta = P(\mU)
    \quad \text{with} \quad
    P(U) := B^{-1} \left[F(U) - s\,U - \mF\right]
  \end{equation}
  if and only if $w$ satisfies
  \begin{equation}
    \half\,w_\zeta\,V = Q(w)
    \quad \text{with} \quad
    Q(w) := P\bigl(\,\Ubar + \half\,w\,V\bigr).
    \label{eq:w_zeta_V}
  \end{equation}

  The two components of $P(U)$
  are quadratic polynomials in $U$,
  and $P(U^\pm) = 0$ by Eq.~\eqref{eq:mF}.
  Therefore,
  the two components of $Q(w)$ are quadratic in $w$ and $Q(\pm 1) = 0$,
  so that
  \begin{equation}
    Q(w) = \half\,(w^2 - 1)\,Q''(0).
  \end{equation}
  Consequently,
  Eq.~\eqref{eq:w_zeta_V}
  is equivalent to
  \begin{equation}
    w_\zeta = \half\,\tau\,(w^2 - 1)
    \quad \text{and} \quad
    Q''(0) = \half\,\tau\,V
    \quad \text{for some $\tau \in \Rset$}.
  \end{equation}
  The differential equation has a solution taking values in $(-1,1)$
  and leading from $-1$ to $1$ if and only if $\tau < 0$;
  the unique solution with $w(0) = 0$ is
  \begin{equation}
    w(\zeta) = \tanh\bigl(-\half\,\tau\,\zeta\bigr).
    \label{eq:solution}
  \end{equation}

  Twice differentiating the definition of $Q$ shows that
  \begin{equation}
    Q''(0) = \tfrac{1}{4}\,B^{-1}\,\mA(V)\,V.
    \label{eq:q''}
  \end{equation}
  Therefore,
  the open line segment from $U^-$ to $U^+$ is an orbit
  if and only if Eq.~\eqref{eq:straight}
  holds for some $\tau < 0$.
  Also,
  \begin{equation}
    Q'(w) = \half\,B^{-1}
    \left[DF\bigl(\,\Ubar + \half\,w\,V\bigr) - s\,I\right] V
  \end{equation}
  by definition,
  whereas $Q'(w) = w\,Q''(0) = \half\,\tau\,w\,V$,
  so setting $w = \pm 1$ yields Eq.~\eqref{eq:eigenvector_relation}.
\end{proof}

\subsection{Viscosity angle}
Equation~\eqref{eq:straight}
is solved the same way as Eq.~\eqref{eq:eigenvector_form}:
taking $V = \rho\,r(\varphi)$ with $\rho \ne 0$
and applying $\mO(\varphi)^{-1}$ yields
\begin{equation}
  \half\,\rho\,\mO(\varphi)^{-1}\,B^{-1}\,\mA\bigl(r(\varphi)\bigr)\,r(\varphi)
  =
  \begin{pmatrix} \tau \\ 0
  \end{pmatrix},
  \label{eq:analog}
\end{equation}
which is analogous to Eq.~\eqref{eq:O^-1_DF_r}.
Then we adopt definitions analogous to
Def.~\ref{def:flux_coefficient_functions}.

\begin{definition}
  \label{def:viscosity_coefficient_functions}
  The \emph{speed and Hugoniot viscosity coefficient functions} are
  \begin{align}
    \mS^B(\varphi) &:=
    r(\varphi)^T\,B^{-1}\,\mA\bigl(r(\varphi)\bigr), \\
    \mH^B(\varphi) &:=
    \ell(\varphi)\,B^{-1}\,\mA\bigl(r(\varphi)\bigr).
  \end{align}
  Also define
  \begin{equation}
    \begin{pmatrix}
      \tilde{\mu}^B & \tilde{\nu}^B \\
      \mu^B & \nu^B
    \end{pmatrix}
    :=
    \begin{pmatrix}
      \mS^B \\
      \mH^B
    \end{pmatrix}\,\mO
    = \mO^{-1}\,B^{-1}\,\mA(r)\,\mO.
    \label{eq:mu^B_nu^B}
  \end{equation}
\end{definition}

We obtain an analog
of Eq.~\eqref{eq:S_Ubar+S^c=s__H_Ubar+H^c=0}:
\begin{equation}
  \begin{pmatrix}
    \mS^B(\varphi)\,r(\varphi) \\
    \mH^B(\varphi)\,r(\varphi)
  \end{pmatrix}
  = \mO(\varphi)^{-1}\,B^{-1}\,\mA\bigl(r(\varphi)\bigr)\,r(\varphi).
\end{equation}
By Eq.~\eqref{eq:analog},
\begin{equation}
  \half\,\rho\,
  \begin{pmatrix}
    \tilde{\mu}^B(\varphi) \\
    \mu^B(\varphi)
  \end{pmatrix}
  =
  \begin{pmatrix} \tau \\ 0
  \end{pmatrix}.
\end{equation}

\begin{proposition}
  \label{prop:straight_rho_varphi}
  Let $\Ubar \in \Rset^2$,
  $\rho \in \Rset \setminus \{0\}$,
  and $\varphi \in (\varphi_\mathrm{ex}, \varphi_\mathrm{ex} + \pi)$;
  define $U^\pm := \Ubar \pm \half\,\rho\,r(\varphi)$.
  If $U^- \toarrow{} U^+$ is an R-H jump,
  a straight orbit leads from $U^-$ to $U^+$ if and only if
  \begin{equation}
    \mu^B(\varphi) = 0
    \label{eq:mu_B=0}
  \end{equation}
  and
  \begin{equation}
    \rho\,\tilde{\mu}^B(\varphi) < 0.
    \label{eq:rho_tilde_mu^B<0}
  \end{equation}
\end{proposition}

\begin{definition}
  A \emph{viscosity angle} is a root $\varphi \in
  (\varphi_\mathrm{ex}, \varphi_\mathrm{ex} + \pi)$
  of $\mu^B(\varphi) = 0$.
\end{definition}

Notice that $\mu^B(\varphi)$ is a homogeneous cubic polynomial.
It satisfies the following identity.

\begin{lemma}
  \label{lem:identity}
  \begin{equation}
    \mu^B_\varphi = 2\,\nu^B - \tilde{\mu}^B.
    \label{eq:mu^B_phi_identity}
  \end{equation}
\end{lemma}

\begin{proof}
  Differentiating $\mu^B := \ell\,B^{-1}\,\mA(r)\,r$
  and using $\ell_\varphi = -r^T$,
  $\tilde{\mu}^B = r^T\,B^{-1}\,\mA(r)\,r$,
  and $\nu^B = \ell\,B^{-1}\,\mA(r_\varphi)\,r =
  \ell\,B^{-1}\,\mA(r)\,r_\varphi$,
  gives Eq.~\eqref{eq:mu^B_phi_identity}.
\end{proof}

\section{Heteroclinic cycle}
\label{sec:Heteroclinic_cycle}

In the solution we shall construct,
a sequence of under-compressive shock waves approaches
three under-compressive shock waves with a common speed
and straight orbits along a triangle,
oriented so they form a heteroclinic cycle joining three equilibria.
Such configurations were considered in Appendix~A of Ref.~\cite{AzeMarPlo01a}
while investigating nonuniqueness of solutions of Riemann problems.

\begin{definition}
  \label{def:heteroclinic_cycle}
  A \emph{heteroclinic cycle with three equilibria} is defined by
  three states $U_a$, $U_b$, $U_c \in \Rset^2$,
  called \emph{vertices},
  and a speed $s_\star \in \Rset$ such that:
  \begin{itemize}
    \item $U_a$, $U_b$, and $U_c$ are distinct and non-collinear; and
    \item $U_a \toarrow{} U_b \toarrow{} U_c \toarrow{} U_a$
      are under-compressive shock waves with speed $s_\star$.
  \end{itemize}
\end{definition}

In this section,
we derive conditions for a quadratic model
to have a heteroclinic cycle
with the special feature that the connecting orbits are straight.
We first assume that the quadratic model $(F, B)$
has three viscosity angles,
which we label $\varphi_0$, $\varphi_1$, and $\varphi_2$.
Next we determine all triangles in state space
with sides inclined along these angles;
the vertices are labeled $U_0$, $U_1$, and $U_2$
so that side $i$ at angle $\varphi_i$ joins $U_i$ to $U_{i+1}$.
These numerical labels are fixed throughout the construction.
We then impose the Rankine--Hugoniot conditions and,
under the activity assumption,
show that the resulting sides are coherently oriented
under-compressive shock waves.
Finally,
the vertices are assigned the labels $U_a$, $U_b$, and $U_c$
appearing in the proof of Theorem~\ref{th:heteroclinic_cycle}
so that Def.~\ref{def:heteroclinic_cycle}
is satisfied.

\subsection{Viscosity angles}
For a heteroclinic cycle with straight connecting orbits,
the three orbits must lie along the sides of a triangle in state space.
In the present context,
we select the excluded angle
$\varphi_\mathrm{ex} \in [-\pi/2, \pi/2)$
so that no side is parallel to $r(\varphi_\mathrm{ex})$.
Because the three side directions are distinct,
they are represented by
three distinct inclination angles
that lie in $(\varphi_\mathrm{ex}, \varphi_\mathrm{ex} + \pi)$.
By Prop.~\ref{prop:straight_rho_varphi},
these inclination angles must be viscosity angles.

To construct a heteroclinic cycle,
we assume that the equation $\mu^B(\varphi) = 0$ has three distinct solutions,
which happens if and only if the homogeneous cubic polynomial $\mu^B$
has positive discriminant.

\begin{assumption}
  \label{assumption:viscosity_angles}
  The quadratic model has three distinct viscosity angles,
  \ie $\Delta \mu^B > 0$.
\end{assumption}

Under this assumption,
let
\begin{equation}
  \varphi_0,\ \varphi_1,\ \varphi_2
  \in (\varphi_\mathrm{ex}, \varphi_\mathrm{ex} + \pi)
\end{equation}
denote the three viscosity angles.
A subscript $i$ on a function of $\varphi$
indicates evaluation at $\varphi_i$;
\eg $\ell_i := \ell(\varphi_i)$.
Subscripts can also be $i + 1$, $i + 2$, and $i - 1$,
computed modulo $3$.
Define
\begin{equation}
  \sigma_{ij} := \ell_i\,r_j = \det(r_i, r_j) = \sin(\varphi_j - \varphi_i)
  \label{eq:sigma_ij}
\end{equation}
for $i$, $j = 0$, $1$, $2$.
Because they are restricted to
$(\varphi_\mathrm{ex}, \varphi_\mathrm{ex} + \pi)$,
the viscosity angles are distinct
if and only if $\sigma_{i,i+1} \ne 0$ for $i = 0$, $1$, $2$.

Also note the important identity
\begin{equation}
  \sigma_{12}\,r_0 + \sigma_{20}\,r_1 + \sigma_{01}\,r_2 = 0,
\end{equation}
which is verified by applying
the linearly independent vectors $\ell_0$ and $\ell_1$
to the left-hand side.
This observation motivates the definition
\begin{equation}
  R_i := \sigma_{i+1,i+2}\,r_i
\end{equation}
for $i = 0$, $1$, $2$,
so that
\begin{equation}
  R_0 + R_1 + R_2 = 0.
  \label{eq:r_sum}
\end{equation}
We also define
\begin{equation}
  \sigma := \sigma_{01}\,\sigma_{12}\,\sigma_{20}.
  \label{eq:sigma}
\end{equation}
Assumption~\ref{assumption:viscosity_angles}
entails that $\sigma \ne 0$.
Consequently, the $2 \times 3$ matrix $(R_0, R_1, R_2)$ has rank~2,
and by Eq.~\eqref{eq:r_sum},
\begin{equation}
  \text{the null space of $(R_0, R_1, R_2)$ is spanned by $(1, 1, 1)^T$.}
  \label{eq:null_space}
\end{equation}

\begin{remark}
  We do not impose an ordering on the viscosity angles;
  in particular, we do not require
  $\varphi_0 < \varphi_1 < \varphi_2$.
\end{remark}

\subsection{Vertices}
\label{subsec:Vertices}
Consider candidates $U_0$, $U_1$, $U_2 \in \Rset^2$
for the three equilibria in a heteroclinic cycle.
In this subsection,
we determine when these states form a triangle
with sides inclined at the viscosity angles.
We do not impose the Rankine--Hugoniot condition yet.

For side $i$,
define
\begin{equation}
  U_i^- := U_i
  \quad \text{and} \quad
  U_i^+ := U_{i+1},
  \quad \text{for $i = 0$, $1$, $2$,}
  \label{eq:corresponding_pairs}
\end{equation}
where subscripts on the vertices are computed modulo $3$.
In particular,
\begin{equation}
  U^+_i = U^-_{i+1}
  \label{eq:coincidences}
\end{equation}
for $i = 0$, $1$, $2$.
We denote the corresponding midpoint states and jumps by
\begin{equation}
  \begin{split}
    \Ubar_i &:= \half\,(U^-_i + U^+_i), \\
    V_i &:= U^+_i - U^-_i.
  \end{split}
  \label{eq:midpoint_and_jump}
\end{equation}
for $i = 0$, $1$, $2$.

\begin{definition}
  \label{def:viscosity_triangle}
  Three states $U_0$, $U_1$, $U_2 \in \Rset^2$
  are said to form a \emph{viscosity triangle}
  if (i)~they are distinct and non-collinear
  and (ii)~$V_i$ is inclined at angle $\varphi_i$ for $i = 0$, $1$, $2$.
\end{definition}

The inclinations of its sides being fixed,
a viscosity triangle is characterized by its scale and position in state space,
which we take to be specified by $\Ubar_0$.

\begin{lemma}
  \label{lem:triangle_size}
  Suppose that $V_0$, $V_1$, and $V_2$ are nonzero.
  Then $V_i$ is inclined at angle $\varphi_i$ for $i = 0$, $1$, $2$
  and $V_0 + V_1 + V_2 = 0$
  if and only if there exists a nonzero $Y \in \Rset$ such that
  \begin{equation}
    \text{$V_i = Y\,R_i$ \quad for $i = 0$, $1$, $2$.}
  \end{equation}
\end{lemma}

\begin{proof}
  For $i = 0$, $1$, $2$,
  if $V_i \ne 0$ is inclined at angle $\varphi_i$,
  there exists some nonzero $k_i \in \Rset$ such that $V_i = k_i\,R_i$.
  As $V_0 + V_1 + V_2 = 0$,
  \begin{equation}
    k_0\,R_0 + k_1\,R_1 + k_2\,R_2 = 0.
    \label{eq:k_R_sum}
  \end{equation}
  By statement~\eqref{eq:null_space},
  there exists a nonzero $Y \in \Rset$
  such that $(k_0, k_1, k_2) = Y\,(1, 1, 1)$.
  Conversely,
  suppose that for some $Y \ne 0$,
  $V_i = Y\,R_i$ for $i = 0$, $1$, $2$.
  Then $V_i \ne 0$ is inclined at viscosity angle $\varphi_i$
  for $i = 0$, $1$, $2$,
  and $V_0 + V_1 + V_2 = 0$
  by virtue of Eq.~\eqref{eq:r_sum}.
\end{proof}

\begin{proposition}
  \label{prop:viscosity_triangle_coordinates}
  Under Assumption~\textup{\ref{assumption:viscosity_angles}},
  viscosity triangles are in bijective correspondence with
  pairs $(\Ubar_0, Y) \in \Rset^2 \times (\Rset\setminus\{0\})$.
  The corresponding jumps and midpoint states are
  \begin{align}
    V_i &= Y\,R_i,
    \label{eq:V_Y_formula} \\
    \Ubar_1 &= \Ubar_0 - \half\,Y\,R_2,
    \label{eq:Ubar1_formula} \\
    \Ubar_2 &= \Ubar_0 + \half\,Y\,R_1.
    \label{eq:Ubar2_formula}
  \end{align}
\end{proposition}

\begin{proof}
  For a viscosity triangle,
  Lemma~\ref{lem:triangle_size} gives a unique $Y \ne 0$
  such that $V_i = Y\,R_i$.
  By Eqs.~\eqref{eq:coincidences}
  and~\eqref{eq:midpoint_and_jump},
  \begin{equation}
    \Ubar_1 - \Ubar_0 = -\half\,V_2,
    \qquad
    \Ubar_2 - \Ubar_0 = \half\,V_1,
  \end{equation}
  which gives Eqs.~\eqref{eq:Ubar1_formula}
  and~\eqref{eq:Ubar2_formula}.

  Conversely, given $(\Ubar_0,Y)$ with $Y \ne 0$,
  define $V_i$ and $\Ubar_i$ by the preceding equations and set
  $U_i^\pm := \Ubar_i\pm\half\,V_i$.
  Using $R_0 + R_1 + R_2 = 0$, one verifies that
  \begin{equation}
    U_i^+ = U_{i+1}^-.
  \end{equation}
  Defining $U_i := U_i^-$,
  these states form a triangle.
  Since $Y \ne 0$ and the viscosity angles are distinct,
  its vertices are distinct and non-collinear,
  and side $i$ is inclined at $\varphi_i$.
\end{proof}

\subsection{Rankine--Hugoniot conditions}
From the 3-parameter family of viscosity triangles
found in Prop.~\ref{prop:viscosity_triangle_coordinates},
we now select those for which the Rankine--Hugoniot
condition~\eqref{eq:RH}
holds on its three sides.
At this stage,
we do not require that the sides have
traveling-wave profiles.

Because side $i$ is inclined at the viscosity angle $\varphi_i$,
the Rankine--Hugoniot condition for that side is equivalent to
\begin{equation}
  \mH_i\,\Ubar_i + \mH^c_i = 0
  \label{eq:triangle_side_RH}
\end{equation}
along with Eq.~\eqref{eq:hoopy_doopy_s}
to determine the propagation speed.
We refer to Eq.~\eqref{eq:triangle_side_RH}
as the \emph{Rankine--Hugoniot midpoint equation} for side $i$.

Using the parametrization of viscosity triangles by
$(\Ubar_0,Y) \in \Rset^2 \times (\Rset\setminus\{0\})$ derived above,
\begin{equation}
  \Ubar_1 = \Ubar_0 - \half\,Y\,R_2,
  \qquad
  \Ubar_2 = \Ubar_0 + \half\,Y\,R_1.
\end{equation}
Introduce
\begin{align}
  (\mu_{ij},\,\nu_{ij}) &:= \mH_i\,\mO_j
  = (\mu_i,\,\nu_i)\,\mO_i^{-1}\,\mO_j,
  \label{eq:mu_nu_ij} \\
  (\mu^B_{ij},\,\nu^B_{ij}) &:= \mH^B_i\,\mO_j
  = (\mu^B_i,\,\nu^B_i)\,\mO_i^{-1}\,\mO_j
  \label{eq:mu_nu^B_ij}
\end{align}
for $i$, $j = 0$, $1$, $2$.
In particular,
$\mu_{ii} = \mu_i$ and $\nu_{ii} = \nu_i$.

The three Rankine--Hugoniot midpoint equations are
\begin{align}
  \mH_0\,\Ubar_0 + \mH^c_0 &= 0, \\
  \mH_1\,\Ubar_0
  - \half\,\mH_1\,R_2\,Y + \mH^c_1 &= 0, \\
  \mH_2\,\Ubar_0
  + \half\,\mH_2\,R_1\,Y + \mH^c_2 &= 0.
\end{align}
Thus,
with
\begin{equation}
  L :=
  {\renewcommand{\arraystretch}{1.3}
    \begin{pmatrix}
      \mH_0 & 0 \\
      \mH_1 & -\half\,\mH_1\,R_2 \\
      \mH_2 & \phantom{-}\half\,\mH_2\,R_1
    \end{pmatrix},
  }
  \label{eq:L}
\end{equation}
the three equations reduce to
\begin{equation}
  L
  \begin{pmatrix}
    \,\Ubar_0 \\
    Y
  \end{pmatrix}
  +
  \begin{pmatrix}
    \mH^c_0 \\
    \mH^c_1 \\
    \mH^c_2
  \end{pmatrix}
  = 0.
  \label{eq:triangle_RH_system}
\end{equation}

To calculate $L$, let
\begin{equation}
  \Delta_{ij}:=
  \det
  \begin{pmatrix}\mH_i\\ \mH_j
  \end{pmatrix}.
  \label{eq:Delta_ij}
\end{equation}
Expansion along the last column of $L$,
followed by the substitution $R_1 = -R_0 - R_2$,
gives
\begin{equation}
  2\,\det L
  = (\mH_1\,R_2)\,\Delta_{02}
  - (\mH_2\,R_2)\,\Delta_{01}
  - (\mH_2\,R_0)\,\Delta_{01}.
\end{equation}
Using the identity
\begin{equation}
  (b\,x)\,\det(a,c) - (c\,x)\,\det(a,b)
  = (a\,x)\,\det(b,c)
\end{equation}
for covectors $a$, $b$, and $c$ and a vector $x$,
we obtain
\begin{equation}
  2\,\det L
  = (\mH_0\,R_2)\,\Delta_{12}
  - (\mH_2\,R_0)\,\Delta_{01}.
  \label{eq:det_L_preliminary}
\end{equation}
Now
\begin{align}
  \mH_0\,R_2 &= \sigma_{01}\,\mu_{02},
  & \sigma_{01}\,\Delta_{12}
  &= \mu_{10}\,\mu_{21} - \mu_1\,\mu_{20}, \\
  \mH_2\,R_0 &= \sigma_{12}\,\mu_{20},
  & \sigma_{12}\,\Delta_{01}
  &= \mu_{01}\,\mu_{12} - \mu_{02}\,\mu_1.
\end{align}
Consequently,
\begin{equation}
  \det L
  = \half \left(\mu_{02}\,\mu_{10}\,\mu_{21}
  - \mu_{01}\,\mu_{12}\,\mu_{20}\right).
  \label{eq:det_L}
\end{equation}

Notice that,
besides the inclination angles
$\varphi_0$, $\varphi_1$, and $\varphi_2$,
the matrix $L$ depends only on
the homogeneous quadratic part of the flux,
\ie on $\mM$,
not on $\mM^c$.
However,
when the inclination angles are taken to be the viscosity angles,
which depend on $B$,
the determinant $\det L$ depends implicitly on the viscosity matrix.

\begin{proposition}
  \label{prop:RH_for_triangle}
  Suppose that
  Assumptions~\textup{\ref{assumption:inhomogeneous}}
  and~\textup{\ref{assumption:viscosity_angles}}
  hold.
  The three Rankine--Hugoniot midpoint
  equations~\eqref{eq:triangle_RH_system}
  have a solution $(\Ubar_0,\,Y) \in \Rset^2 \times \Rset$
  if and only if $\det L \ne 0$.
  In this case,
  \begin{equation}
    Y = \frac{4\,\sigma\,m}{\det L},
    \label{eq:Y_formula}
  \end{equation}
  and the solution
  of system~\eqref{eq:triangle_RH_system}
  represents the unique viscosity triangle
  satisfying the three Rankine--Hugoniot midpoint equations.
\end{proposition}

\begin{proof}
  By the definition of the model parameter matrix,
  \begin{equation}
    (\mH_i,\,\mH^c_i) = \bigl(1,\,\cos(2\,\varphi_i),\,\sin(2\,\varphi_i)\bigr)
    \,(\mM,\,\mM^c).
  \end{equation}
  Therefore,
  \begin{equation}
    \det
    \begin{pmatrix}
      \mH_0 & \mH^c_0 \\
      \mH_1 & \mH^c_1 \\
      \mH_2 & \mH^c_2
    \end{pmatrix}
    = -4\,\sigma\,m.
    \label{eq:H_model_determinant}
  \end{equation}
  By hypothesis $m \ne 0$ and $\sigma \ne 0$,
  so that the columns of this matrix are linearly independent.

  If $\det L = 0$,
  then the third column of $L$ lies in the span of its first two columns,
  whereas $(\mH^c_0,\mH^c_1,\mH^c_2)^T$
  is linearly independent of those columns.
  Thus, system~\eqref{eq:triangle_RH_system} has no solution.
  Conversely,
  if $\det L \ne 0$,
  system~\eqref{eq:triangle_RH_system}
  has a unique solution,
  and Cramer's rule gives Eq.~\eqref{eq:Y_formula}.
  As $Y \ne 0$,
  Prop.~\ref{prop:viscosity_triangle_coordinates}
  provides the viscosity triangle,
  which satisfies the three Rankine--Hugoniot midpoint equations.
\end{proof}

We say that the viscosity angles are \emph{triangle-regular}
if $\det L \ne 0$,
and that the quadratic model
is \emph{triangle-regular} if its viscosity angles are triangle-regular.

\begin{assumption}
  \label{assumption:triangle-regular}
  The quadratic model is \emph{triangle-regular}, \ie
  \begin{equation}
    \det L \ne 0.
  \end{equation}
\end{assumption}

\subsection{Common speed}
The propagation speeds $s_0$, $s_1$, and $s_2$ of the R-H jumps
for a triangle with distinct and non-collinear vertices
can be obtained from Eq.~\eqref{eq:hoopy_doopy_s}.
However,
we deduce from the following general result that
these speeds necessarily coincide.

\begin{proposition}[Triple shock rule~\cite{IsaMarPlo88}]
  \label{prop:triple_shock_speeds}
  If $U_0 \toarrow{s_0} U_1 \toarrow{s_1} U_2 \toarrow{s_2} U_0$
  are R-H jumps,
  then either $s_0 = s_1 = s_2$ or $U_0$, $U_1$, and $U_2$ are collinear.
\end{proposition}

\begin{proof}
  Summing the Rankine--Hugoniot conditions
  \begin{align}
    -s_0\,(U_1 - U_0) + F(U_1) - F(U_0) &= 0, \\
    -s_1\,(U_2 - U_1) + F(U_2) - F(U_1) &= 0, \\
    -s_2\,(U_0 - U_2) + F(U_0) - F(U_2) &= 0
  \end{align}
  yields
  \begin{equation}
    (s_1 - s_0)\,(U_1 - U_0) + (s_1 - s_2)\,(U_0 - U_2) = 0.
  \end{equation}
  If $U_1 - U_0$ and $U_0 - U_2$ are linearly independent,
  then $s_0 = s_1 = s_2$.
\end{proof}

The common speed of the three jump discontinuities
in a viscosity triangle is denoted $s_\star$.

\subsection{Orientation for active viscosity angles}
Suppose now that the three prescribed inclination angles
$\varphi_0$, $\varphi_1$, and $\varphi_2$
are viscosity angles for a viscosity matrix $B$ with $\det B > 0$.
Thus,
\begin{equation}
  \text{$\mu^B_i = 0$
  \quad for \quad $i = 0$, $1$, $2$.}
\end{equation}
According to Prop.~\ref{prop:straight_rho_varphi},
the straight orbit associated with side $i$
leads from $U^-_i$ to $U^+_i$
if $\rho_i\,\tilde{\mu}^B_i < 0$,
and in the reverse direction if
$\rho_i\,\tilde{\mu}^B_i > 0$.
We show that when all three viscosity angles are active,
the three products $\rho_i\,\tilde{\mu}^B_i$ have the same sign.
Consequently, the three straight orbits are oriented coherently
around the triangle.

Define
\begin{equation}
  \mP^B := \mu^B\,\tilde{\nu}^B - \nu^B\,\tilde{\mu}^B.
\end{equation}
The definition~\eqref{eq:mu^B_nu^B}
reveals that
\begin{equation}
  \mP^B = \det(B^{-1})\,\mP.
  \label{eq:P_B_P}
\end{equation}
Hence, $\mP^B$ and $\mP$ have the same sign.
At a viscosity angle,
\begin{equation}
  \mP^B_i = -\nu^B_i\,\tilde{\mu}^B_i.
  \label{eq:P_B_at_viscosity_angle}
\end{equation}

\begin{proposition}
  \label{prop:orientation}
  Suppose that the three distinct viscosity angles
  $\varphi_0$, $\varphi_1$, and $\varphi_2$ are active.
  Then
  \begin{equation}
    \rho_0\,\tilde{\mu}^B_0, \qquad
    \rho_1\,\tilde{\mu}^B_1, \qquad
    \rho_2\,\tilde{\mu}^B_2
    \label{eq:orientation_quantities}
  \end{equation}
  have the same sign,
  and the three straight connecting orbits are oriented
  cyclically around the triangle.
\end{proposition}

\begin{proof}
  Since the viscosity angles are active,
  Def.~\ref{def:active} gives
  \begin{equation}
    \text{$\mP_i > 0$
    \quad for \quad $i = 0$, $1$, $2$.}
  \end{equation}
  Equation~\eqref{eq:P_B_P} then implies that
  $\mP^B_i > 0$.
  By Eq.~\eqref{eq:P_B_at_viscosity_angle},
  \begin{equation}
    \nu^B_i\,\tilde{\mu}^B_i < 0.
  \end{equation}
  Thus, $2\,\nu^B_i$ and $-\tilde{\mu}^B_i$ have the same sign,
  and identity~\eqref{eq:mu^B_phi_identity}
  yields
  \begin{equation}
    \sgn\tilde{\mu}^B_i = -\sgn \mu^B_\varphi(\varphi_i).
    \label{eq:tilde_mu_B_mu_B_phi_sign}
  \end{equation}

  Since $\mu^B$ is a homogeneous cubic with the three distinct roots
  $\varphi_0$, $\varphi_1$, and $\varphi_2$,
  there is a nonzero constant $K_B$ such that
  \begin{equation}
    \mu^B(\varphi) = K_B\,\prod_{j=0}^2 \sin(\varphi-\varphi_j).
  \end{equation}
  Differentiating and evaluating at the roots shows that the products
  \begin{equation}
    \sigma_{12}\,\mu^B_\varphi(\varphi_0), \qquad
    \sigma_{20}\,\mu^B_\varphi(\varphi_1), \qquad
    \sigma_{01}\,\mu^B_\varphi(\varphi_2)
  \end{equation}
  all equal $-K_B\,\sigma_{01}\,\sigma_{12}\,\sigma_{20} = -K_B\,\sigma$,
  so they have the same sign.
  Equation~\eqref{eq:tilde_mu_B_mu_B_phi_sign}
  proves that the three quantities
  \begin{equation}
    \sigma_{12}\,\tilde{\mu}^B_0, \qquad
    \sigma_{20}\,\tilde{\mu}^B_1, \qquad
    \sigma_{01}\,\tilde{\mu}^B_2
  \end{equation}
  have the same sign.

  Finally, Eq.~\eqref{eq:V_Y_formula} gives
  \begin{equation}
    \rho_i = Y\,\sigma_{i+1,i+2},
  \end{equation}
  so that
  \begin{equation}
    \rho_i\,\tilde{\mu}^B_i = Y\,\sigma_{i+1,i+2}\,\tilde{\mu}^B_i.
  \end{equation}
  Hence,
  the three products~\eqref{eq:orientation_quantities}
  have the same sign.
  By Prop.~\ref{prop:straight_rho_varphi},
  if this common sign is negative,
  the three straight orbits are directed from $U_i^-$ to $U_i^+$,
  whereas if it is positive,
  all three directions are reversed.
  In either case,
  the three straight connecting orbits
  are oriented cyclically around the triangle.
\end{proof}

\begin{assumption}
  \label{assumption:active}
  The three viscosity angles are active,
  \ie $\mP_i > 0$ for $i = 0$, $1$, $2$.
\end{assumption}

\begin{proposition}
  \label{prop:saddles}
  Suppose that the three prescribed inclination angles
  are active viscosity angles for a viscosity matrix $B$
  with $\det B > 0$.
  Then $U_0$, $U_1$, and $U_2$
  lie in the strictly hyperbolic region.
\end{proposition}

\begin{proof}
  By Prop.~\ref{prop:orientation},
  the three products
  $\rho_i\,\tilde{\mu}^B_i$ have the same sign.
  Consider the matrix
  \begin{equation}
    M_1 := B^{-1}\left[DF(U_1) - s_\star\,I\right].
  \end{equation}
  By Eq.~\eqref{eq:eigenvector_relation},
  $r_0$ and $r_1$ are eigenvectors of $M_1$
  with eigenvalues
  \begin{equation}
    \half\,\rho_0\,\tilde{\mu}^B_0
    \quad\text{and}\quad
    -\half\,\rho_1\,\tilde{\mu}^B_1,
  \end{equation}
  respectively.
  These eigenvalues have opposite signs.
  Therefore, $\det M_1 < 0$.
  Since $\det B > 0$,
  \begin{equation}
    \det\left[DF(U_1) - s_\star\,I\right]<0.
  \end{equation}
  Hence,
  the two eigenvalues $\lambda_1(U_1)$ and $\lambda_2(U_1)$
  of $DF(U_1)$ are real and distinct and satisfy
  \begin{equation}
    [\lambda_1(U_1) - s_\star]\,[\lambda_2(U_1) - s_\star] < 0.
  \end{equation}
  In particular,
  $U_1$ lies in the strictly hyperbolic region.
  The same is true for $U_0$ and $U_2$.
\end{proof}

Thus, when the three prescribed inclination angles
are active viscosity angles,
the three straight connecting orbits are automatically
oriented coherently around the triangle.
Moreover, all three vertices lie in the strictly hyperbolic region.

\subsection{Existence of a heteroclinic cycle}
The preceding results can be summarized as follows.

\begin{theorem}
  \label{th:heteroclinic_cycle}
  Under Assumptions~\textup{\ref{assumption:inhomogeneous}},
  \textup{\ref{assumption:viscosity_matrix}},
  \textup{\ref{assumption:viscosity_angles}},
  \textup{\ref{assumption:triangle-regular}},
  and~\textup{\ref{assumption:active}},
  a unique heteroclinic cycle
  with straight connecting orbits exists.
  In addition, the vertices lie in the strictly hyperbolic region.
\end{theorem}

\begin{proof}
  Proposition~\ref{prop:RH_for_triangle}
  determines a unique viscosity triangle satisfying the R-H conditions.
  By Prop.~\ref{prop:triple_shock_speeds},
  the three R-H jumps have a common speed $s_\star$.

  By Prop.~\ref{prop:orientation},
  the three straight connecting orbits are oriented
  cyclically around the uniquely determined triangle.
  We now assign the letter labels to its vertices according to this orientation.
  If the common sign of the
  quantities~\eqref{eq:orientation_quantities}
  is negative,
  set
  \begin{equation}
    (U_a, U_b, U_c) := (U_0, U_1, U_2),
  \end{equation}
  whereas if the common sign is positive,
  set
  \begin{equation}
    (U_a, U_b, U_c) := (U_0, U_2, U_1).
  \end{equation}
  In either case,
  Prop.~\ref{prop:straight_rho_varphi}
  gives straight connecting orbits from $U_a$ to $U_b$,
  from $U_b$ to $U_c$,
  and from $U_c$ to $U_a$.

  The R-H conditions and the common speed imply that
  $F(U) - s_\star\,U$ has the same value at all three vertices.
  Hence, the three states are equilibria of the same traveling wave
  system~\eqref{eq:traveling_wave_system},
  and the three connecting orbits form a heteroclinic cycle.

  The final assertion follows from Prop.~\ref{prop:saddles}.
\end{proof}

\section{Sequence of under-compressive shock waves}
\label{sec:Sequence_of_under-compressive_shock_waves}

We now construct a sequence of under-compressive shock waves
that approaches the heteroclinic cycle with vertices $U_a$, $U_b$, and $U_c$
guaranteed by Theorem~\ref{th:heteroclinic_cycle}.
Throughout this section,
we use numerical subscripts for the oriented heteroclinic cycle:
set
\begin{equation}
  U_0 := U_a, \qquad U_1 := U_b, \qquad U_2 := U_c,
\end{equation}
and for $i = 0$, $1$, $2$,
let $\varphi_i$ be the viscosity angle of the connecting orbit
from $U^-_i := U_i$ to $U^+_i := U_{i+1}$,
let $\Ubar_i := \half\,(U^-_i + U^+_i)$
and define $V_i$ and $\rho_i$
through $V_i = U^+_i - U^-_i = \rho_i\,r_i$,
with subscripts computed modulo~$3$.
(These numerical labels need not agree with
  the ones used while constructing the heteroclinic orbit
in Sec.~\ref{sec:Heteroclinic_cycle}.)
In particular,
Prop.~\ref{prop:straight_rho_varphi}
gives
\begin{equation}
  \rho_i\,\tilde{\mu}_i^B < 0
  \label{eq:oriented_cycle_sign}
\end{equation}
for $i = 0$, $1$, $2$.

\begin{definition}
  \label{def:shock_sequence}
  Suppose a heteroclinic cycle
  with straight connecting orbits at the viscosity angles
  joins strictly hyperbolic states
  $U_a$, $U_b$, $U_c \in \Rset^2$ and has speed $s_\star \in \Rset$.
  A \emph{convergent shock sequence} for this heteroclinic cycle
  consists of sequences
  $\{ U_a^n \}_{n=0}^\infty$,
  $\{ U_b^n \}_{n=0}^\infty$,
  and $\{ U_c^n \}_{n=0}^\infty$
  of strictly hyperbolic states such that:
  \begin{itemize}
    \item $U_a^n \toarrow{} U_b^n \toarrow{} U_c^n \toarrow{} U_a^{n+1}$
      are under-compressive shock waves inclined at the viscosity angles
      $\varphi_0$, $\varphi_1$, and $\varphi_2$,
      respectively,
      for $n \in \Nset$;
    \item their speeds $s_0^n$, $s_1^n$, and $s_2^n$ are ordered as in
      \begin{equation}
        s_0^n < s_1^n < s_2^n < s_0^{n+1} < s_\star
        \label{eq:speed_inequalities}
      \end{equation}
      for $n \in \Nset$; and
    \item as $n \to \infty$, the speeds increase to $s_\star$ and
      \begin{equation}
        U_a^n \to U_a, \qquad
        U_b^n \to U_b, \qquad
        U_c^n \to U_c.
        \label{eq:convergence}
      \end{equation}
  \end{itemize}
\end{definition}

\subsection{Barycentric coordinates}
By Def.~\ref{def:heteroclinic_cycle},
$U_a$, $U_b$, and $U_c$ are non-collinear,
so that every state $U \in \Rset^2$ has unique barycentric coordinates
\begin{equation}
  \kappa(U) = \bigl(\kappa_0(U), \kappa_1(U), \kappa_2(U)\bigr)^T
  \in \Rset^3
\end{equation}
such that
\begin{equation}
  U = \kappa_0(U)\,U_a + \kappa_1(U)\,U_b + \kappa_2(U)\,U_c,
  \qquad \kappa_0(U) + \kappa_1(U) + \kappa_2(U) = 1.
  \label{eq:barycentric}
\end{equation}
Notice that $\kappa(U)$ is an affine linear function of $U$.
Equation~\eqref{eq:barycentric_lemma}
below expresses $U$ in terms of its barycentric coordinates
and the midpoints and jumps of the heteroclinic cycle.

\begin{lemma}
  \label{lem:barycentric_lemma}
  For any state $U \in \Rset^2$,
  \begin{equation}
    U = \Ubar_i + \half\left[\kappa_{i+1}(U)
    - \kappa_i(U) \right] V_i
    + \half\,\kappa_{i+2}(U)\,(V_{i+1} - V_{i+2}).
    \label{eq:barycentric_lemma}
  \end{equation}
\end{lemma}

\begin{proof}
  Because of the matching equations $U^-_{j+1} = U^+_j$,
  Eq.~\eqref{eq:barycentric}
  requires
  \begin{equation}
    U = \kappa_i(U)\,U^-_i + \kappa_{i+1}(U)\,U^+_i
    + \kappa_{i+2}(U)\,U^+_{i+1}.
  \end{equation}
  Inserting $U^\pm_i = \Ubar_i \pm \half\,V_i$
  and $U^+_{i+1} = \Ubar_i + \half\,V_i + V_{i+1}
  = \Ubar_i + \half\,V_{i+1} - \half\,V_{i+2}$
  (because $V_i + V_{i+1} + V_{i+2} = 0$)
  yields Eq.~\eqref{eq:barycentric_lemma}.
\end{proof}

The utility of barycentric coordinates is that
the coordinate $\kappa_{i+2}$ is constant
on a line parallel to side $i$.

\begin{lemma}
  If $U^- \ne U^+$,
  then $U^+ - U^-$ is inclined at the viscosity angle $\varphi_i$
  if and only if
  \begin{equation}
    \kappa_{i+2}(U^-) = \kappa_{i+2}(U^+).
    \label{eq:parallel_to_side_i}
  \end{equation}
\end{lemma}

\begin{proof}
  Take $U = U^-$ and $U = U^+$ in Eq.~\eqref{eq:barycentric_lemma}
  and subtract to find
  \begin{equation}
    U^+ - U^- = a\,V_i
    + \half\,\left[\kappa_{i+2}(U^+) - \kappa_{i+2}(U^-)\right]
    (V_{i+1} - V_{i+2})
  \end{equation}
  for a certain $a \in \Rset$.
  Applying $\ell_i$ shows that
  \begin{equation}
    \ell_i\,(U^+ - U^-) =
    \half\,\left[\kappa_{i+2}(U^+) - \kappa_{i+2}(U^-)\right]
    \ell_i\,(V_{i+1} - V_{i+2}).
  \end{equation}
  Using Eqs.~\eqref{eq:sigma_ij}
  and~\eqref{eq:V_Y_formula},
  we calculate that
  $\ell_i\,(V_{i+1} - V_{i+2}) = 2\,Y\,\sigma_{i,i+1}\,\sigma_{i+2,i} \ne 0$.
  Therefore,
  $\ell_i\,(U^+ - U^-) = 0$ if and only if
  Eq.~\eqref{eq:parallel_to_side_i}
  holds.
\end{proof}

\subsection{Shock maps}
Fix $i \in \{0, 1, 2\}$.
If $U^- \ne U^+$,
then $U^- \toarrow{} U^+$ is an R-H jump
inclined at the viscosity angle $\varphi_i$
if and only if
\begin{align}
  &\half\,\mH_i\,(U^- + U^+) + \mH^c_i = 0, \\
  &\kappa_{i+2}(U^+) = \kappa_{i+2}(U^-).
\end{align}
This affine linear relationship
between $U^-$ and $U^+$ is equivalent to a linear relationship
between the barycentric coordinates $\kappa(U^-)$ and $\kappa(U^+)$.

\begin{assumption}
  \label{assumption:mu_nonzero}
  We assume that $\mu_i \ne 0$ for $i = 0$, $1$, $2$.
\end{assumption}

For $i = 0$, $1$, $2$, define
\begin{equation}
  c_i :=
  \frac{\sigma_{i,i+1}\,\mu_{i,i+2} - \sigma_{i+2,i}\,\mu_{i,i+1}
  }{\sigma_{i+1,i+2}\,\mu_i}.
  \label{eq:c_i}
\end{equation}

\begin{proposition}
  \label{prop:shock_map}
  Suppose $U^- \ne U^+$.
  Then $U^- \toarrow{} U^+$ is an R-H jump inclined at the
  viscosity angle $\varphi_i$ if and only if
  \begin{equation}
    \begin{split}
      \kappa_i(U^+) &= \kappa_{i+1}(U^-) - c_i\,\kappa_{i+2}(U^-), \\
      \kappa_{i+1}(U^+) &= \kappa_i(U^-) + c_i\,\kappa_{i+2}(U^-), \\
      \kappa_{i+2}(U^+) &= \kappa_{i+2}(U^-).
    \end{split}
    \label{eq:shock_map}
  \end{equation}
\end{proposition}

\begin{proof}
  Take $U$ to be $\Ubar := \half\,(U^- + U^+)$
  in Eq.~\eqref{eq:barycentric_lemma}
  and multiply on the left by $\mH_i$.
  According to Eq.~\eqref{eq:V_Y_formula},
  $V_j = Y\,R_j$.
  Therefore,
  \begin{align}
    \mH_i\,V_i &= Y\,\sigma_{i+1,i+2}\,\mu_i, \\
    \mH_i\,(V_{i+1} - V_{i+2})
    &= Y\left(\sigma_{i+2,i}\,\mu_{i,i+1} - \sigma_{i,i+1}\,\mu_{i,i+2}\right).
  \end{align}
  Thus, the midpoint equation $\mH_i\,\Ubar + \mH_i^c = 0$ is equivalent to
  \begin{equation}
    0 = \left[\kappa_{i+1}(\Ubar)-\kappa_i(\Ubar)\right]
    \sigma_{i+1,i+2}\,\mu_i - \kappa_{i+2}(\Ubar)
    \left(\sigma_{i,i+1}\,\mu_{i,i+2} - \sigma_{i+2,i}\,\mu_{i,i+1}\right).
  \end{equation}
  By Assumption~\ref{assumption:mu_nonzero}
  and the definition~\eqref{eq:c_i} of $c_i$,
  this equation is equivalent to
  \begin{equation}
    \kappa_{i+1}(\Ubar) - \kappa_i(\Ubar) = c_i\,\kappa_{i+2}(\Ubar).
    \label{eq:midpoint_RH_barycentric}
  \end{equation}
  When subtracted from and added to
  $\kappa_i(\Ubar) + \kappa_{i+1}(\Ubar) = 1 - \kappa_{i+2}(\Ubar)$,
  this equation gives
  \begin{equation}
    \begin{split}
      2\,\kappa_i(\Ubar) &= 1 + (-1 - c_i)\,\kappa_{i+2}(\Ubar), \\
      2\,\kappa_{i+1}(\Ubar) &= 1 + (-1 + c_i)\,\kappa_{i+2}(\Ubar).
    \end{split}
    \label{eq:shock_map_prelim}
  \end{equation}
  Because $\kappa_i(U)$ is an affine linear function of $U$,
  $2\,\kappa_j(\Ubar) = \kappa_j(U^-) + \kappa_j(U^+)$;
  in addition, $\kappa_{i+2}(\Ubar) = \kappa_{i+2}(U^-)$.
  Therefore, after rearrangement,
  Eqs.~\eqref{eq:shock_map_prelim}
  become
  \begin{align}
    \kappa_i(U^+) &= 1 - \kappa_i(U^-) + (-1 - c_i)\,\kappa_{i+2}(U^-), \\
    \kappa_{i+1}(U^+) &= 1 - \kappa_{i+1}(U^-) + (-1 +
    c_i)\,\kappa_{i+2}(U^-),
  \end{align}
  which are equivalent to the first two of Eqs.~\eqref{eq:shock_map}.
\end{proof}

System~\eqref{eq:shock_map}
has the form
\begin{equation}
  \kappa(U^+) = M_i\,\kappa(U^-),
\end{equation}
where
\begin{equation}
  M_0 =
  \begin{pmatrix}
    0 & 1 & -c_0 \\
    1 & 0 & c_0 \\
    0 & 0 & 1
  \end{pmatrix},
  \qquad
  M_1 =
  \begin{pmatrix}
    1 & 0 & 0 \\
    -c_1 & 0 & 1 \\
    c_1 & 1 & 0
  \end{pmatrix},
  \qquad
  M_2 =
  \begin{pmatrix}
    0 & c_2 & 1 \\
    0 & 1 & 0 \\
    1 & -c_2 & 0
  \end{pmatrix}.
  \label{eq:M_i}
\end{equation}

\subsection{Iteration}
\label{subsec:Iteration}
Let
\begin{equation}
  M := M_2\,M_1\,M_0
\end{equation}
be the \emph{return map}.
Refer to Fig.~\ref{fig:u_v}.

\begin{proposition}
  \label{prop:iteration}
  Let $U^0_a \in \Rset^2$.
  There exist sequences
  $\{ U_a^n \}_{n=0}^\infty$,
  $\{ U_b^n \}_{n=0}^\infty$,
  and $\{ U_c^n \}_{n=0}^\infty$
  of states such that for all $n \in \Nset$,
  \begin{equation}
    \begin{split}
      \kappa(U^n_a) &= M^n\,\kappa(U^0_a), \\
      \kappa(U^n_b) &= M_0\,\kappa(U^n_a), \\
      \kappa(U^n_c) &= M_1\,\kappa(U^n_b).
    \end{split}
    \label{eq:barycentric_relations}
  \end{equation}
  For each $n \in \Nset$,
  if $U_a^n \ne U_b^n$, $U_b^n \ne U_c^n$, and $U_c^n \ne U_a^{n+1}$,
  then $U_a^n \toarrow{} U_b^n \toarrow{} U_c^n \toarrow{} U_a^{n+1}$
  are R-H jumps inclined at the viscosity angles
  $\varphi_0$, $\varphi_1$, and $\varphi_2$,
  respectively.
\end{proposition}

\begin{proof}
  Calculate the barycentric coordinates of $U^0_a \in \Rset^2$
  and apply $M_0$
  to obtain the barycentric coordinates of the state $U^0_b$,
  \begin{equation}
    \kappa(U^0_b) = M_0\,\kappa(U^0_a),
  \end{equation}
  which uniquely determine $U^0_b$.
  According to Prop.~\ref{prop:shock_map},
  $U^0_a \toarrow{} U^0_b$ is an R-H jump
  inclined at the viscosity angle $\varphi_0$
  provided $U^0_b \ne U^0_a$.
  Next calculate $U^0_c$ such that
  \begin{equation}
    \kappa(U^0_c) = M_1\,\kappa(U^0_b);
  \end{equation}
  then $U^0_b \toarrow{} U^0_c$ is an R-H jump
  inclined at the viscosity angle $\varphi_1$
  if $U^0_c \ne U^0_b$.
  Similarly, calculate $U^1_a$ such that
  \begin{equation}
    \kappa(U^1_a) = M_2\,\kappa(U^0_c) = M\,\kappa(U^0_a);
  \end{equation}
  then $U^0_c \toarrow{} U^1_a$ is an R-H jump
  inclined at the viscosity angle $\varphi_2$
  when $U^1_a \ne U^0_c$.

  Continuing in this fashion,
  we generate $U_a^n$, $U_b^n$, and $U_c^n$
  satisfying Eqs.~\eqref{eq:barycentric_relations}.
  For $n \in \Nset$,
  if $U_a^n \ne U_b^n$, $U_b^n \ne U_c^n$, and $U_c^n \ne U_a^{n+1}$,
  then Prop.~\ref{prop:shock_map}
  shows that $U_a^n \toarrow{} U_b^n \toarrow{} U_c^n \toarrow{} U_a^{n+1}$
  are R-H jumps inclined at the viscosity angles
  $\varphi_0$, $\varphi_1$, and $\varphi_2$,
  respectively.
\end{proof}

\subsection{Return map}
To determine the properties of the return map $M$,
let
\begin{equation}
  e_0 := (1, 0, 0)^T, \qquad
  e_1 := (0, 1, 0)^T, \qquad
  e_2 := (0, 0, 1)^T
\end{equation}
be the barycentric coordinate vectors of $U_a$, $U_b$, and $U_c$.
The maps $M_i$ send these vectors successively to one another:
\begin{equation}
  e_1 = M_0\,e_0, \qquad e_2 = M_1\,e_1, \qquad e_0 = M_2\,e_2.
\end{equation}
In particular,
$M\,e_0 = e_0$,
so the matrix $M$ has the form
\begin{equation}
  M =
  \begin{pmatrix}
    1 & * \\
    0 & P
  \end{pmatrix}
\end{equation}
with $P$ being a $2 \times 2$ matrix.
Thus,
if $\kappa' := (\kappa_1, \kappa_2)^T$,
the return map sends $\kappa'$ to $P\,\kappa'$.

The two columns of $P$ can be obtained
without multiplying the three $3\times3$ matrices;
indeed, they are the last two components of $M\,e_1$ and $M\,e_2$.
For the first column,
\begin{equation}
  e_1
  \xmapsto{M_0}
  e_0
  \xmapsto{M_1}
  \begin{pmatrix}
    1 \\
    -c_1 \\
    c_1
  \end{pmatrix}
  \xmapsto{M_2}
  \begin{pmatrix}
    * \\
    -c_1 \\
    1 + c_1\,c_2
  \end{pmatrix}.
\end{equation}
Similarly for the second column,
\begin{equation}
  e_2
  \xmapsto{M_0}
  \begin{pmatrix}
    -c_0 \\
    c_0 \\
    1
  \end{pmatrix}
  \xmapsto{M_1}
  \begin{pmatrix}
    -c_0 \\
    1 + c_0\,c_1 \\
    c_0\,(1 - c_1)
  \end{pmatrix}
  \xmapsto{M_2}
  \begin{pmatrix}
    * \\
    1 + c_0\,c_1 \\
    -c_0\,(1 + c_1\,c_2) - c_2
  \end{pmatrix}.
\end{equation}
Consequently,
\begin{equation}
  P =
  \begin{pmatrix}
    -c_1 & 1 + c_0\,c_1 \\
    1 + c_1\,c_2 & -c_0\,(1 + c_1\,c_2) - c_2
  \end{pmatrix}.
  \label{eq:return_matrix}
\end{equation}

Define
\begin{equation}
  \chi := c_0 + c_1 + c_2 + c_0\,c_1\,c_2.
  \label{eq:chi}
\end{equation}
Then
\begin{equation}
  \det P = -1, \qquad
  \tr P = -\chi,
  \label{eq:det_tr}
\end{equation}
so that
\begin{equation}
  \det(P - \Lambda\,I) = \Lambda^2 + \chi\,\Lambda - 1.
\end{equation}

For the sequence of shock waves to (a)~converge
and (b)~fit together into a solution,
the return-map iteration must converge monotonically.
Accordingly,
we require $P$ to have an eigenvalue that is positive as well as stable.
A sufficient condition is the following assumption.

\begin{assumption}
  \label{assumption:c_positive}
  We assume that $c_i > 0$ for $i = 0$, $1$, $2$.
\end{assumption}

Several crucial inequalities result from this assumption.
By definition~\eqref{eq:chi},
$\chi > 0$.
According to the formulas~\eqref{eq:det_tr},
the stable eigenvalue of $P$ is positive:
explicitly,
\begin{equation}
  \Lambda_s := \frac{2}{\chi + \sqrt{\chi^2 + 4}},
  \label{eq:Lambda_s}
\end{equation}
has the property
\begin{equation}
  0 < \Lambda_s < 1.
  \label{eq:Lambda_bound}
\end{equation}
In addition, $c_0\,\Lambda_s < c_0/\chi < 1$,
so that
\begin{equation}
  1 + c_0\,c_1 > 0, \qquad
  c_1 + \Lambda_s > 0, \qquad
  1 - c_0\,\Lambda_s > 0;
\end{equation}
these inequalities are used
during the analysis of the iteration.
In particular,
the vector
\begin{equation}
  \begin{pmatrix}
    1 + c_0\,c_1 \\
    c_1 + \Lambda_s
  \end{pmatrix}
  \label{eq:stable_vector}
\end{equation}
is nonzero.
A direct calculation using $\Lambda_s^2 + \chi\,\Lambda_s - 1 = 0$
shows that this vector lies in the kernel of $P - \Lambda_s\,I$.
Thus, it is an eigenvector of $P$ with eigenvalue $\Lambda_s$.

\subsection{Sequence construction}
\label{subsec:Sequence_construction}
The convergent shock sequence is constructed
by choosing the initial state $U^0_a$ as follows.

\begin{proposition}
  \label{prop:limiting_behavior}
  Let $\omega > 0$,
  and let $U^0_a$ have barycentric coordinates
  \begin{equation}
    \begin{split}
      \kappa_1(U_a^0)
      &= \omega\,(1 + c_0\,c_1), \\
      \kappa_2(U_a^0)
      &= \omega\,(c_1 + \Lambda_s), \\
      \kappa_0(U_a^0)
      &= 1 - \kappa_1(U_a^0) - \kappa_2(U_a^0).
    \end{split}
    \label{eq:kappa_Ua0}
  \end{equation}
  Take
  $\{ U_a^n \}_{n=0}^\infty$,
  $\{ U_b^n \}_{n=0}^\infty$,
  and $\{ U_c^n \}_{n=0}^\infty$
  to be the sequences constructed
  in Prop.~\textup{\ref{prop:iteration}}
  from $U_a^0$.
  Then $U_a^n \to U_a$, $U_b^n \to U_b$, and $U_c^n \to U_c$
  at the rate $O(\Lambda_s^n)$
  as $n \to \infty$.
\end{proposition}

\begin{proof}
  For $n \in \Nset$,
  the barycentric coordinates of $U_a^n$ are
  $\kappa(U_a^n) = M^n\,\kappa(U_a^0)$.
  Because the vector~\eqref{eq:stable_vector}
  is an eigenvector of $P$,
  \begin{equation}
    \begin{split}
      \kappa_1(U_a^n)
      &:= \omega\,\Lambda_s^n\,(1 + c_0\,c_1), \\
      \kappa_2(U_a^n)
      &:= \omega\,\Lambda_s^n\,(c_1 + \Lambda_s), \\
      \kappa_0(U_a^n)
      &:= 1 - \kappa_1(U_a^n) - \kappa_2(U_a^n),
    \end{split}
    \label{eq:kappa_Uan}
  \end{equation}
  The inequality $\abs{\Lambda_s} < 1$ implies that
  $\kappa(U_a^n) \to e_0$ as $n \to \infty$
  at the rate $O(\Lambda_s^n)$,
  so that $U_a^n \to U_a$ at the same rate.
  Because $U_b^n$ and $U_c^n$ have barycentric coordinates
  \begin{align}
    \kappa(U_b^n) &= M_0\,\kappa(U_a^n), \label{eq:kappa_Ubn} \\
    \kappa(U_c^n) &= M_1\,M_0\,\kappa(U_a^n), \label{eq:kappa_Ucn}
  \end{align}
  $\kappa(U_b^n) \to e_1$
  and $\kappa(U_c^n) \to e_2$,
  and thus $U_b^n \to U_b$ and $U_c^n \to U_c$,
  at that rate as $n \to \infty$.
\end{proof}

\begin{proposition}
  \label{prop:types}
  If $\omega > 0$ is sufficiently small,
  the sequences
  $\{ U_a^n \}_{n=0}^\infty$,
  $\{ U_b^n \}_{n=0}^\infty$,
  and $\{ U_c^n \}_{n=0}^\infty$
  constructed in Prop.~\textup{\ref{prop:limiting_behavior}}
  lie in the strictly hyperbolic region
  and the R-H jumps
  $U_a^n \toarrow{} U_b^n \toarrow{} U_c^n \toarrow{} U_a^{n+1}$
  are under-compressive shock waves
  for all $n \in \Nset$.
\end{proposition}

\begin{proof}
  Concerning an R-H jump $U^- \toarrow{} U^+$ inclined at a viscosity angle:
  \begin{itemize}
    \item $U^-$ and $U^+$ belong to the strictly hyperbolic region
      if and only if
      \begin{equation}
        \Delta(U^-) > 0
        \quad \text{and} \quad
        \Delta(U^+) > 0,
      \end{equation}
      where $\Delta(U)$ is the discriminant of $DF(U)$;

    \item a straight traveling wave orbit leads from $U^-$ to $U^+$
      if and only if
      \begin{equation}
        \tau(U^+ - U^-) < 0,
      \end{equation}
      where $\tau\bigl(\rho\,r(\varphi)\bigr)
      := \half\,\rho\,\tilde{\mu}^B(\varphi)$; and

    \item as $\det B > 0$, $U^-$ and $U^+$ are saddle point equilibria
      if and only if
      \begin{equation}
        \det\left[DF(U^-) - s\,I\right] < 0
        \quad \text{and} \quad
        \det\left[DF(U^+) - s\,I\right] < 0,
      \end{equation}
      where $s$ is the speed of $U^- \toarrow{} U^+$.
  \end{itemize}
  By continuity, there exists $\delta > 0$ such that
  if $U'_a \in B_\delta(U_a)$ while $U'_b$, $U'_c$, and $U''_a$
  have barycentric coordinates
  \begin{equation}
    \kappa(U'_b) = M_0\,\kappa(U'_a), \qquad
    \kappa(U'_c) = M_1\,\kappa(U'_b), \qquad
    \kappa(U''_a) = M_2\,\kappa(U'_c),
  \end{equation}
  then the strict hyperbolicity and orientation inequalities above hold
  for the three corresponding pairs.
  In particular,
  the orientation inequalities imply that
  the states in each pair are distinct.
  Hence,
  by Prop.~\ref{prop:shock_map},
  the three pairs are R-H jumps inclined at the respective viscosity angles.
  Their propagation speeds depend continuously on $U'_a$,
  so, after decreasing $\delta$ if necessary,
  the saddle-point inequalities above also hold.
  Choose $\omega > 0$ so that $U_a^0 \in B_\delta(U_a)$.
  For all $n \in \Nset$,
  $U_a^n \in B_\delta(U_a)$ because $\abs{\Lambda_s} < 1$,
  so that the three inequalities hold
  when $U^- \toarrow{} U^+$ equals
  $U_a^n \toarrow{} U_b^n$,
  $U_b^n \toarrow{} U_c^n$,
  or $U_c^n \toarrow{} U_a^{n+1}$.
\end{proof}

\subsection{Speeds}
For use in the speed calculation,
define
\begin{equation}
  \tilde{\mu}_{ij} := \mS_i\,r_j
\end{equation}
and
\begin{equation}
  b_i := (c_i - 1)\,\sigma_{i+1,i+2}\,\tilde{\mu}_i
  - 2\,\sigma_{i,i+1}\,\tilde{\mu}_{i,i+2}
  \label{eq:b_i}
\end{equation}
for $i$, $j = 0$, $1$, $2$.

\begin{proposition}
  \label{prop:shock_speed}
  Suppose $U^-$ and $U^+$ are distinct states
  with $U^+ - U^-$ inclined at the viscosity angle $\varphi_i$;
  set $\Ubar := \half\,(U^- + U^+)$.
  If the Rankine--Hugoniot midpoint equation holds for $\Ubar$,
  then the propagation speed is given by
  \begin{equation}
    s = s_\star + \half\,Y\,b_i\,\kappa_{i+2}(U^-).
    \label{eq:shock_speed}
  \end{equation}
\end{proposition}

\begin{proof}
  Take $U$ to be $\Ubar$ in Eq.~\eqref{eq:barycentric_lemma}.
  As in the proof of Prop.~\ref{prop:shock_map},
  the equation
  $s = \mS_i\,\Ubar + \mS^c_i$
  for the propagation speed reads
  \begin{equation}
    \begin{split}
      s - s_\star &= \half\,Y \left[\kappa_{i+1}(\Ubar) - \kappa_i(\Ubar)\right]
      \sigma_{i+1,i+2}\,\tilde{\mu}_i \\
      &\quad - \half\,Y\,\kappa_{i+2}(\Ubar)
      \left(2\,\sigma_{i,i+1}\,\tilde{\mu}_{i,i+2}
      + \sigma_{i+1,i+2}\,\tilde{\mu}_i\right).
    \end{split}
  \end{equation}
  By Eq.~\eqref{eq:midpoint_RH_barycentric},
  this becomes
  \begin{equation}
    s - s_\star
    = \half\,Y\,b_i\,\kappa_{i+2}(\Ubar).
  \end{equation}
  Here $\kappa_{i+2}(\Ubar) = \kappa_{i+2}(U^-)$.
\end{proof}

The coefficient $b_i$ can be expressed in terms of $\mP$,
defined in Def.~\ref{def:mu_nu_P}.
For $i$, $j = 0$, $1$, $2$,
\begin{equation}
  \tilde{\mu}_i\,\mu_{ij}
  - \mu_i\,\tilde{\mu}_{ij}
  = \det
  \begin{pmatrix}
    \tilde{\mu}_i & \tilde{\mu}_{ij} \\
    \mu_i & \mu_{ij}
  \end{pmatrix}
  = \det\left[
    \begin{pmatrix}
      \mS_i \\
      \mH_i
    \end{pmatrix}
  \,(r_i, r_j)\right]
  = -\mP_i\,\sigma_{ij}.
\end{equation}
Thus,
\begin{equation}
  \mP_i\,\sigma_{ij}
  = \mu_i\,\tilde{\mu}_{ij}
  - \tilde{\mu}_i\,\mu_{ij}.
  \label{eq:mu_mutilde_sigma_P}
\end{equation}

It follows from Eq.~\eqref{eq:c_i}
that
\begin{equation}
  c_i - 1
  =
  2\,\frac{
    \sigma_{i,i+1}\,\mu_{i,i+2}
  }{
    \sigma_{i+1,i+2}\,\mu_i
  }.
\end{equation}
Therefore,
$b_i = 2\,\sigma_{i,i+1}
\left(\tilde{\mu}_i\,\mu_{i,i+2} - \mu_i\,\tilde{\mu}_{i,i+2}\right)/\mu_i$,
\ie
\begin{equation}
  b_i = 2\,\sigma_{i+2,i}\,\sigma_{i,i+1}\,\frac{\mP_i}{\mu_i},
  \label{eq:b_i_simplified}
\end{equation}
where the last equality follows from
Eq.~\eqref{eq:mu_mutilde_sigma_P}.

\begin{proposition}
  \label{prop:sequence_speeds}
  The speeds of the jump discontinuities constructed in
  Prop.~\textup{\ref{prop:limiting_behavior}}
  are
  \begin{align}
    s_0^n &= s_\star
    + \half\,Y\,\omega\,\Lambda_s^n\,b_0\,(c_1 + \Lambda_s), \\
    s_1^n &= s_\star
    + \half\,Y\,\omega\,\Lambda_s^n\,b_1\,(1 - c_0\,\Lambda_s), \\
    s_2^n &= s_\star
    + \half\,Y\,\omega\,\Lambda_s^{n+1}\,b_2\,(1 + c_0\,c_1).
    \label{eq:shock_speeds}
  \end{align}
\end{proposition}

\begin{proof}
  The barycentric coordinates transverse to the three
  successive limiting sides are obtained from
  Eqs.~\eqref{eq:kappa_Uan}--\eqref{eq:kappa_Ucn}
  as follows.
  First,
  \begin{equation}
    \kappa_2(U_a^n) = \omega\,\Lambda_s^n\,(c_1 + \Lambda_s).
  \end{equation}
  Second,
  $\kappa(U^n_b) = M_0\,\kappa(U^n_a)$
  and the first row $(0, 1, -c_0)$ of $M_0$
  applied to $(*, 1 + c_0\,c_1, c_1 + \Lambda_s)^T$ equals $1 -
  c_0\,\Lambda_s$,
  so that
  \begin{equation}
    \kappa_0(U_b^n) = \omega\,\Lambda_s^n\,(1 - c_0\,\Lambda_s).
  \end{equation}
  Third,
  $M_2\,\kappa(U^n_c) = \kappa(U^{n+1}_a)$
  and the second row of $M_2$ is $(0, 1, 0)$,
  so that
  \begin{align}
    \kappa_1(U_c^n) = \omega\,\Lambda_s^{n+1}\,(1 + c_0\,c_1).
  \end{align}
  The formulas~\eqref{eq:shock_speeds}
  follow from Prop.~\ref{prop:shock_speed}.
\end{proof}

\begin{assumption}
  \label{assumption:speed_ordering}
  We assume that
  \begin{equation}
    Y\,b_0\,(c_1 + \Lambda_s)
    < Y\,b_1\,(1 - c_0\Lambda_s)
    < Y\,b_2\,\Lambda_s\,(1 + c_0\,c_1)
    < Y\,b_0\,\Lambda_s\,(c_1 + \Lambda_s)
    < 0.
    \label{eq:speed_ordering_condition}
  \end{equation}
\end{assumption}

Because $\omega > 0$,
this assumption implies the following \emph{speed inequalities}.

\begin{proposition}
  \label{prop:speed_inequalities}
  The speeds of the jump discontinuities constructed in
  Prop.~\textup{\ref{prop:limiting_behavior}}
  satisfy
  \begin{equation}
    s_0^n < s_1^n < s_2^n < s_0^{n+1} < s_\star.
    \label{eq:speed_inequalities_in_proposition}
  \end{equation}
  In particular, these speeds increase to $s_\star$ as $n \to \infty$.
\end{proposition}

\subsection{Weak solution}
To show that a self-similar function
$U \in L^\infty(\Rset; \Rset^2)$ is a weak solution,
we employ the \emph{Dafermos function}~\cite{Daf26}
\begin{equation}
  \mD(\xi) := -\xi\,U(\xi) + F\bigl(U(\xi)\bigr)
  + \int_{\xi_0}^{\xi} U(\xi')\,d\xi',
\end{equation}
where $\xi_0 \in \Rset$ is arbitrary but fixed.
As seen from Eq.~\eqref{eq:Dafermos},
$U$ is a weak solution if and only if $\mD$ is essentially constant
(\ie its distributional derivative is zero).
Proposition~7.1 in Ref.~\cite{PloSchMar26a} establishes that
if $U$ is a weak solution
and $s$ is an essential-image discontinuity,
then the Rankine--Hugoniot condition holds
for each $U^- \in \Aessim^-(U, s)$ and $U^+ \in \Aessim^+(U, s)$.
The following result can be viewed as a converse
that extends to $L^\infty$ self-similar functions
the standard Rankine--Hugoniot gluing criterion at a single speed.

\begin{lemma}
  \label{lem:RH_gluing}
  Let $U \in L^\infty(\Rset; \Rset^2)$
  and let $\mD$ be its Dafermos function.
  Suppose that $\mD$ is essentially constant
  in each of the intervals $(-\infty, s_\star)$
  and $(s_\star, \infty)$.
  If the Rankine--Hugoniot condition
  \begin{equation}
    -s_\star\,(U^+ - U^-) + F(U^+) - F(U^-) = 0
  \end{equation}
  holds for some
  \begin{equation}
    U^- \in \Aessim^-(U, s_\star),
    \qquad
    U^+ \in \Aessim^+(U, s_\star),
  \end{equation}
  then $U$ is a weak solution.
\end{lemma}

\begin{proof}
  Let $\mD^-$ and $\mD^+$ denote the constant values
  of $\mD$ in $(-\infty, s_\star)$
  and $(s_\star, \infty)$, respectively.
  Then
  \begin{equation}
    \mF^\pm(\xi) := \mD^\pm - \int_{\xi_0}^{\xi} U(\xi')\,d\xi'
  \end{equation}
  is Lipschitz continuous.
  Moreover, there are sets $\mN^\pm$ of measure zero such that
  \begin{align}
    &\text{$-\xi\,U(\xi) + F\bigl(U(\xi)\bigr) = \mF^-(\xi)$
    \quad if $\xi < s_\star$ and $\xi \notin \mN^-$,} \\
    &\text{$-\xi\,U(\xi) + F\bigl(U(\xi)\bigr) = \mF^+(\xi)$
    \quad if $\xi > s_\star$ and $\xi \notin \mN^+$.}
  \end{align}

  We show that
  \begin{equation}
    -s_\star\,U^- + F(U^-) = \mF^-(s_\star).
    \label{eq:left_flux_trace}
  \end{equation}
  Indeed, since $U^- \in \Aessim^-(U,s_\star)$,
  for every $r > 0$ and every neighborhood $\mO$ of $U^-$,
  the set
  \begin{equation}
    (s_\star - r, s_\star) \cap U^{-1}[\mO] \setminus \mN^-
  \end{equation}
  has positive measure.
  Consequently, we can choose a sequence $\{ \xi_j \}_{j=0}^\infty$
  with $\xi_j < s_\star$
  such that $\xi_j \to s_\star$ and $U(\xi_j) \to U^-$ as $j \to \infty$.
  Thus,
  \begin{equation}
    \mF^-(s_\star)
    = \lim_{j \to \infty} \mF^-(\xi_j)
    = \lim_{j \to \infty}
    \left[-\xi_j\,U(\xi_j) + F\bigl(U(\xi_j)\bigr)\right]
    = -s_\star\,U^- + F(U^-),
  \end{equation}
  proving Eq.~\eqref{eq:left_flux_trace}.
  Similarly,
  \begin{equation}
    -s_\star\,U^+ + F(U^+) = \mF^+(s_\star).
    \label{eq:right_flux_trace}
  \end{equation}

  The Rankine--Hugoniot condition says that
  \begin{equation}
    -s_\star\,U^- + F(U^-) = -s_\star\,U^+ + F(U^+).
  \end{equation}
  Hence, Eqs.~\eqref{eq:left_flux_trace}
  and~\eqref{eq:right_flux_trace} imply
  \begin{equation}
    \mF^-(s_\star) = \mF^+(s_\star).
  \end{equation}
  From the definition of $\mF^\pm$ we conclude that $\mD^- = \mD^+$.
  Therefore,
  $\mD$ is essentially constant on $\Rset$,
  so that $U$ is a weak solution.
\end{proof}

\subsection{Existence of the convergent shock sequence}
Recall Def.~\ref{def:shock_sequence}.
The preceding development gives the following result.

\begin{theorem}
  \label{th:shock_sequence}
  Under Assumptions~\textup{\ref{assumption:inhomogeneous}},
  \textup{\ref{assumption:viscosity_matrix}},
  \textup{\ref{assumption:viscosity_angles}},
  \textup{\ref{assumption:triangle-regular}},
  \textup{\ref{assumption:active}},
  \textup{\ref{assumption:mu_nonzero}},
  \textup{\ref{assumption:c_positive}},
  and~\textup{\ref{assumption:speed_ordering}},
  there exists a convergent shock sequence
  for the unique heteroclinic cycle
  with straight connecting orbits
  given by Theorem~\textup{\ref{th:heteroclinic_cycle}}.
\end{theorem}

\begin{proof}
  The heteroclinic cycle with three equilibria
  exists by Theorem~\ref{th:heteroclinic_cycle}.
  By Prop.~\ref{prop:types},
  for all sufficiently small $\omega > 0$,
  the sequences
  $\{ U_a^n \}_{n=0}^\infty$,
  $\{ U_b^n \}_{n=0}^\infty$,
  and $\{ U_c^n \}_{n=0}^\infty$ of states
  generated in Prop.~\ref{prop:iteration}
  from the initial state $U_a^0$
  defined in Prop.~\ref{prop:limiting_behavior}
  are such that:
  \begin{itemize}
    \item $U_a^n \toarrow{} U_b^n \toarrow{} U_c^n \toarrow{} U_a^{n+1}$
      are R-H jumps inclined at the viscosity angles
      $\varphi_0$, $\varphi_1$, and $\varphi_2$,
      respectively,
      for $n \in \Nset$ by Prop.~\ref{prop:iteration};
    \item $\lim_{n\to\infty} U_a^n = U_a$,
      $\lim_{n\to\infty} U_b^n = U_b$,
      and $\lim_{n\to\infty} U_c^n = U_c$
      by Prop.~\ref{prop:limiting_behavior};
    \item the sequences lie in the strictly hyperbolic region
      and the R-H jumps are under-compressive shock waves
      by Prop.~\ref{prop:types};
    \item the R-H jumps have speeds $s_0^n$, $s_1^n$, and $s_2^n$,
      respectively, for $n \in \Nset$
      by Prop.~\ref{prop:sequence_speeds}; and
    \item the speeds have the ordering~\eqref{eq:speed_inequalities}
      and increase to $s_\star$ as $n \to \infty$
      by Prop.~\ref{prop:speed_inequalities}.
  \end{itemize}
  Thus, a convergent shock sequence exists for the heteroclinic cycle.
\end{proof}

\begin{proposition}
  \label{prop:exotic_discontinuity}
  Suppose that a convergent shock sequence
  approaches a heteroclinic cycle with vertices
  $U_a$, $U_b$, and $U_c$ and common speed $s_\star$.
  Then the shock sequence determines
  a bounded self-similar weak solution $U$
  satisfying
  \begin{equation}
    \Aessim^-(U, s_\star) = \{\,U_a, U_b, U_c\,\},
    \qquad
    \Aessim^+(U, s_\star) = \{\,U_a\,\}.
  \end{equation}
  In particular, $U$ has an exotic discontinuity
  at $s_\star$ and infinite total variation
  in every neighborhood of $s_\star$.
\end{proposition}

\begin{proof}
  Define
  \begin{equation}
    U(\xi) =
    \begin{cases}
      U_a^0 & \text{if $\xi < s_0^0$,} \\
      U_b^n & \text{if $s_0^n < \xi < s_1^n$ for some $n \in \Nset$,} \\
      U_c^n & \text{if $s_1^n < \xi < s_2^n$ for some $n \in \Nset$,} \\
      U_a^{n+1} & \text{if $s_2^n < \xi < s_0^{n+1}$ for some $n
      \in \Nset$,} \\
      U_a & \text{if $\xi > s_\star$.}
    \end{cases}
  \end{equation}
  The values of $U$ at the omitted speeds can be assigned arbitrarily.
  The three state sequences converge,
  so $U \in L^\infty(\Rset; \Rset^2)$.

  If $\epsilon > 0$ and $\delta > 0$,
  there exists $N \in \Nset$ such that
  $s_0^N \in (s_\star - \epsilon, s_\star)$
  and $\abs{U_b^N - U_b} < \delta$.
  As $U(\xi) = U_b^N$ when $\xi \in (s_0^N, s_1^N)$,
  the Lebesgue measure of $(s_\star - \epsilon, s_\star) \cap
  U^{-1}[B_\delta(U_b)]$
  is no less than $s_1^N - s_0^N > 0$;
  thus $U_b \in \Aessim^-(U, s_\star)$.
  Similarly, $U_a$ and $U_c$ belong to $\Aessim^-(U, s_\star)$.
  Of course,
  $\Aessim^+(U, s_\star) = \{\,U_a\,\}$
  because $U(\xi) = U_a$ for $\xi > s_\star$.

  The function $U$ is constant in $(-\infty, s_0^0)$
  and between successive shock speeds within $(-\infty, s_\star)$.
  Therefore, the Dafermos function $\mD$ is constant
  on each of these intervals.
  The Rankine--Hugoniot condition implies
  that the constant values of $\mD$ agree across each shock speed.
  Since the shock speeds have no accumulation point in $(-\infty, s_\star)$,
  $\mD$ is essentially constant in this interval.
  Also, the function $U$, and therefore $\mD$,
  is constant in $(s_\star, \infty)$.
  As $U_c \toarrow{s_\star} U_a$ is an R-H jump
  by Theorem~\ref{th:heteroclinic_cycle},
  Lemma~\ref{lem:RH_gluing}
  implies that $U$ is a self-similar weak solution.

  To show that no other states belong to $\Aessim^-(U, s_\star)$,
  suppose $U_d \notin \{\,U_a, U_b, U_c\,\}$.
  Let $\delta > 0$ be the distance from $U_d$ to the closest vertex.
  There exists $\epsilon > 0$ such that
  for almost every $\xi \in (s_\star - \epsilon, s_\star)$,
  the distance from $U(\xi)$ to one of
  $U_a$, $U_b$, or $U_c$ is less than $\delta/2$.
  Thus,
  $(s_\star - \epsilon, s_\star) \cap U^{-1}[B_{\delta/2}(U_d)]$
  has Lebesgue measure zero,
  so that $U_d \notin \Aessim^-(U,s_\star)$.
  We conclude that $\Aessim^-(U, s_\star) = \{\,U_a, U_b, U_c\,\}$.

  Now let $\delta$ be the minimum of
  $\abs{U_b - U_a}$, $\abs{U_c - U_b}$, and $\abs{U_a - U_c}$.
  By convergence of the state and speed sequences,
  in any open neighborhood of $s_\star$,
  there are infinitely many jump discontinuities in $U$
  of size at least $\delta/2$,
  so that the total variation of $U$ in this neighborhood is infinite.
\end{proof}

\section{Models with heteroclinic cycles}
\label{sec:Models_with_heteroclinic_cycles}

We turn to finding a class of quadratic models for which
the assumptions in Theorem~\ref{th:heteroclinic_cycle}
hold.

Schaeffer and~Shearer~\cite{SchShe87}
developed a two-parameter normal form for quadratic flux models
that are strictly hyperbolic except at the origin.
For this kind of model,
the flux components are homogeneous quadratic polynomials,
so that $m = 0$.
To make $m \ne 0$,
we augment this form by adding certain linear terms.

\begin{definition}
  \label{def:schaeffer--shearer}
  A quadratic model is in \emph{Schaeffer--Shearer normal form}
  if its flux has the form
  \begin{equation}
    F_{a, b, c}(u, v) =
    \begin{pmatrix}
      \half\,a\,u^2 + b\,u\,v + \half\,v^2 + c\,v \\
      \half\,b\,u^2 + u\,v - c\,u
    \end{pmatrix},
    \label{eq:SS_normal_form}
  \end{equation}
  where $a$, $b \in \Rset$, $a \ne 1 + b^2$,
  and $c \in \{0, 1\}$.
  Such a model falls in \emph{Case~I} provided
  \begin{equation}
    4\,a - 3\,b^2 < 0.
    \label{eq:SS_Case_I}
  \end{equation}
\end{definition}

For this model,
$m = \half\,c\,(1 + b^2 - a)$;
thus, Assumption~\ref{assumption:inhomogeneous}
holds if $c = 1$.
As shown below,
Case~I models with $c = 1$ typically admit heteroclinic cycles.

For later use, we observe that
\begin{equation}
  \mA(r)\,r =
  \half\,
  \begin{pmatrix}
    a + 1 \\ b
  \end{pmatrix}
  + \half\,\cos(2\,\varphi)
  \begin{pmatrix}
    a - 1 \\ b
  \end{pmatrix}
  + \sin(2\,\varphi)
  \begin{pmatrix}
    b \\ 1
  \end{pmatrix}.
  \label{eq:Arr_SS}
\end{equation}

\subsection{Active viscosity angles}
\label{subsec:Active_viscosity_angles}

\begin{proposition}
  \label{prop:SS_Case_I_has_distinct_active}
  Suppose a quadratic model is in
  Schaeffer--Shearer Case~I normal form
  and its viscosity matrix is parabolic.
  Then it has three distinct active viscosity angles.
  In fact, $\mP(\varphi) > 0$ for all $\varphi \in \Rset$.
\end{proposition}

\begin{proof}
  Introducing $p := B\,r$ and $q := \mA(r)\,r$,
  definition~\eqref{eq:mu^B_nu^B}
  becomes
  \begin{equation}
    \mu^B = \ell\,B^{-1}\,\mA(r)\,r
    = \det(r, B^{-1}\,q)
    = \frac{\det(p, q)}{\det B},
  \end{equation}
  where $\det B > 0$ because $B$ is parabolic.
  We have $q_\varphi = 2\,\mA(r)\,r_\varphi$,
  so that by definition~\eqref{eq:mP},
  \begin{equation}
    \det(q, q_\varphi) = -2\,\mP.
  \end{equation}
  Direct calculation gives
  \begin{equation}
    \begin{split}
      \mP(\varphi)
      &= \sin^2\varphi + b\,\cos\varphi\,\sin\varphi
      + (b^2 - a)\,\cos^2\varphi \\
      &= \left(\sin\varphi + \half\,b\,\cos\varphi\right)^2
      + \left(\tfrac{3}{4}\,b^2 - a\right)\,\cos^2\varphi.
    \end{split}
    \label{eq:P_SS}
  \end{equation}
  By inequality~\eqref{eq:SS_Case_I},
  $\mP(\varphi) > 0$ for all $\varphi \in \Rset$.
  In particular,
  $q(\varphi) \ne 0$ for all $\varphi \in \Rset$.

  Let $\hat q := q/\abs{q}$.
  There exists a smooth phase function $\theta^q$ such that
  $\hat{q}(\varphi) = r\bigl(\theta^q(\varphi)\bigr)$
  for all $\varphi \in \Rset$.
  Likewise,
  $p = B\,r$ never vanishes because $\det B \ne 0$,
  so there exists a smooth phase function $\theta^p$ such that
  $\hat p := p/\abs{p} = r\bigl(\theta^p\bigr)$.
  In these terms,
  \begin{equation}
    (\det B)\,\mu^B/(\abs{p}\,\abs{q})
    = \det(\hat{p}, \hat{q})
    = \sin\bigl(\theta^q - \theta^p\bigr),
  \end{equation}
  so that $\mu^B(\varphi) = 0$ if and only if
  $\theta^q(\varphi) - \theta^p(\varphi)$ is a multiple of $\pi$.

  Now $\theta^q$ is strictly decreasing
  and $\theta^p$ is strictly increasing:
  \begin{align}
    \theta^q_\varphi = \det(\hat{q}, \hat{q}_\varphi)
    &= \det(q, q_\varphi) / \abs{q}^2 = -2\,\mP / \abs{q}^2 < 0, \\
    \theta^p_\varphi = \det(\hat{p}, \hat{p}_\varphi)
    &= \det(p, p_\varphi) / \abs{p}^2 = \det B / \abs{p}^2 > 0.
  \end{align}
  Equation~\eqref{eq:Arr_SS} shows that
  $q$ traces a nondegenerate ellipse once
  as $\varphi$ varies over an interval of length $\pi$.
  Since $q$ never vanishes and $\theta^q_\varphi < 0$,
  this ellipse has winding number $-1$ about the origin.
  Hence,
  \begin{equation}
    \theta^q(\varphi + \pi) - \theta^q(\varphi) = -2\,\pi.
  \end{equation}
  On the other hand,
  because $\det B > 0$,
  $p = B\,r$ traces an ellipse once counterclockwise
  as $\varphi$ varies over an interval of length $2\,\pi$,
  so that
  \begin{equation}
    \theta^p(\varphi + \pi) - \theta^p(\varphi) = \pi
  \end{equation}
  for all $\varphi \in \Rset$.
  Consequently,
  $\theta^q - \theta^p$ decreases monotonically by $3\,\pi$
  as $\varphi$ varies in an interval of length $\pi$.
  Therefore,
  $\mu^B$ has three distinct roots.
  They are active because $\mP(\varphi) > 0$ for all $\varphi \in \Rset$.
\end{proof}

\subsection{Heteroclinic cycles}
\label{subsec:Heteroclinic_cycles}

\begin{theorem}
  \label{th:SS_Case_I_has_heteroclinic_cycle}
  Suppose that a quadratic model
  has flux written in Schaeffer--Shearer normal form.
  Assume that it is inhomogeneous \textup{(}$c = 1$\textup{)}
  and belongs to Case~I \textup{(}$4\,a - 3\,b^2 < 0$\textup{)},
  and assume that the viscosity matrix is parabolic.
  This model has a heteroclinic cycle
  with straight connecting orbits
  if and only if it is triangle-regular.
  In this case, the heteroclinic cycle is unique.
\end{theorem}

\begin{proof}
  Assumptions~\ref{assumption:inhomogeneous}
  and~\ref{assumption:viscosity_matrix}
  hold by hypothesis,
  while Assumptions~\ref{assumption:viscosity_angles}
  and~\ref{assumption:active}
  follow from Prop.~\ref{prop:SS_Case_I_has_distinct_active}.
  If the model is triangle-regular,
  Theorem~\ref{th:heteroclinic_cycle}
  gives a unique heteroclinic cycle
  with straight connecting orbits.

  Conversely, suppose that such a heteroclinic cycle exists.
  Its three sides form a viscosity triangle satisfying
  the Rankine--Hugoniot midpoint equations.
  Proposition~\ref{prop:RH_for_triangle}
  implies that $\det L \ne 0$,
  so the model is triangle-regular.
\end{proof}

\section{Perturbation from the identity viscosity matrix}
\label{sec:Perturbation_from_the_identity_viscosity_matrix}

The flux function $F$
for a quadratic model~\eqref{eq:quadratic_flux}
is determined by the six coefficients of $\mA$
and the four coefficients of $\mA^c$.
The viscosity matrix $B$ is determined by its four components.

\begin{definition}
  \label{def:quadratic_models}
  The \emph{space of quadratic models} is $\scF \times \scB$,
  where $\scF$ is the 10-dimensional vector space
  of parameters for quadratic flux functions
  and $\scB$ is the vector space of $2 \times 2$-matrices.
\end{definition}

In this section,
we focus on quadratic models that belong to
an open subset of $\scF \times \scB$
having a specific model $(F^\star, B^\star)$ in its closure:
\begin{itemize}
  \item $F^\star := F_{a,b,c}$ is written in Schaeffer--Shearer normal form;
  \item $F^\star$ is inhomogeneous \textup{(}$c = 1$\textup{)}
    and belongs to Case~I \textup{(}$4\,a - 3\,b^2 < 0$\textup{)};
  \item $B^\star := I$.
\end{itemize}
For example, the Schaeffer--Shearer flux $F_{-1,0,1}$
has these properties.

Many of the assumptions in
Theorem~\ref{th:shock_sequence}
are verified easily when the viscosity matrix is the identity matrix.
However,
Assumption~\ref{assumption:mu_nonzero}
($\mu_i \ne 0$)
is impossible when $B = I$ because $\mu = \mu^I$.
Therefore,
to establish existence of a convergent shock sequence,
we will perturb the viscosity matrix $B$ away from the identity matrix.

\subsection{Viscosity-angle identities and the identity-viscosity limit}
We record some identities for later use.

\begin{lemma}
  \label{lem:identities}
  Suppose that $\varphi_0$, $\varphi_1$, and $\varphi_2$
  are viscosity angles.
  For $i$, $j = 0$, $1$, $2$,
  \begin{align}
    \tilde{\mu}_i &= (r_i^T\,B\,r_i)\,\tilde{\mu}^B_i,
    \label{eq:tilde_mu_i_identity} \\
    \mu_i &= (\ell_i\,B\,r_i)\,\tilde{\mu}^B_i,
    \label{eq:mu_i_identity} \\
    \mu^B_{ij} &= \nu^B_i\,\sigma_{ij},
    \label{eq:mu^B_ij_identity} \\
    \mP_i &= -(\det B)\,\nu^B_i\,\tilde{\mu}^B_i.
    \label{eq:mP_i_identity}
  \end{align}
\end{lemma}

\begin{proof}
  As $\mu^B_i = 0$,
  definition~\eqref{eq:mu^B_nu^B}
  implies that $\tilde{\mu}^B_i\,r_i = B^{-1}\,\mA(r_i)\,r_i$;
  on the other hand,
  definition~\eqref{eq:mu_nu}
  implies that
  $(\tilde{\mu}_i, \mu_i)^T = \mO^{-1}\,\mA(r_i)\,r_i$.
  Identities~\eqref{eq:mu_i_identity}
  and~\eqref{eq:tilde_mu_i_identity}
  follow.
  By definition~\eqref{eq:mu_nu^B_ij},
  $(\mu^B_{ij}, \nu^B_{ij}) = (\mu^B_i, \nu^B_i)\,\mO_i^{-1}\,\mO_j$,
  so $\mu^B_{ij} = \nu^B_i\,\sigma_{ij}$.
  Equation~\eqref{eq:P_B_P}
  says that $(\det B)^{-1}\,\mP_i = \mP^B_i = -\nu^B_i\,\tilde{\mu}^B_i$.
\end{proof}

\begin{lemma}
  \label{lem:det_L}
  If $B = I$,
  \begin{equation}
    \det L^\star = -\sigma^\star\,\nu_0^\star\,\nu_1^\star\,\nu_2^\star.
    \label{eq:det_L_identity_viscosity}
  \end{equation}
  In particular,
  if the three viscosity angles are active,
  then the model is triangle-regular.
\end{lemma}

\begin{proof}
  Substitution of Eq.~\eqref{eq:mu^B_ij_identity}
  into Eq.~\eqref{eq:det_L}
  gives Eq.~\eqref{eq:det_L_identity_viscosity}.
  If the viscosity angles are active,
  then $-\nu_i^\star\,\tilde{\mu}_i^\star > 0$,
  so $\nu_i^\star \ne 0$ for $i = 0$, $1$, $2$.
  Since the viscosity angles are distinct,
  $\sigma^\star \ne 0$,
  so that $\det L^\star \ne 0$.
\end{proof}

The preceding lemma and
Prop.~\ref{prop:SS_Case_I_has_distinct_active}
with $B = I$ have the following corollary.

\begin{corollary}
  \label{cor:identity_viscosity_assumptions}
  Assumptions~\textup{\ref{assumption:inhomogeneous}},
  \textup{\ref{assumption:viscosity_matrix}},
  \textup{\ref{assumption:viscosity_angles}},
  \textup{\ref{assumption:triangle-regular}},
  and~\textup{\ref{assumption:active}}
  hold for $(F^\star, B^\star)$.
\end{corollary}

Consequently, Theorem~\ref{th:heteroclinic_cycle}
gives a unique heteroclinic cycle with straight connecting orbits,
which we denote
\begin{equation}
  U_a^\star \toarrow{} U_b^\star \toarrow{} U_c^\star
  \toarrow{} U_a^\star.
\end{equation}
Set
\begin{equation}
  U_0^\star := U_a^\star, \qquad
  U_1^\star := U_b^\star, \qquad
  U_2^\star := U_c^\star.
\end{equation}
Let $\varphi_{\mathrm{ex}} \in [-\pi/2, \pi/2)$
be such that $\mu(\varphi_{\mathrm{ex}}) \ne 0$.
For $i = 0$, $1$, $2$,
let $\varphi_i^\star \in (\varphi_{\mathrm{ex}}, \varphi_{\mathrm{ex}} + \pi)$
be the inclination angle of the heteroclinic orbit
$U_i^\star \toarrow{} U_{i+1}^\star$
and define
\begin{equation}
  \Ubar_i^\star := \half\,(U_i^\star + U_{i+1}^\star)
  \quad \text{and} \quad
  V_i^\star := U_{i+1}^\star - U_i^\star = \rho_i^\star\,r_i^\star,
\end{equation}
with subscripts computed modulo~$3$.
In particular,
\begin{equation}
  \rho_i^\star\,\tilde{\mu}_i^\star < 0
  \label{eq:oriented_identity_cycle_sign}
\end{equation}
for $i = 0$, $1$, $2$.

\begin{lemma}
  \label{lem:sigma_m_negative}
  We have
  \begin{equation}
    \sigma^\star\,m^\star < 0.
    \label{eq:sigma_m_negative}
  \end{equation}
\end{lemma}

\begin{proof}
  As $\rho_i^\star
  =Y^\star\,\sigma_{i+1,i+2}^\star$,
  inequality~\eqref{eq:oriented_identity_cycle_sign} implies
  \begin{equation}
    Y^\star\,\sigma_{i+1,i+2}^\star\,\tilde{\mu}_i^\star < 0
  \end{equation}
  for $i=0$, $1$, $2$.
  Multiplying these inequalities for $i=0$, $1$, $2$ gives
  \begin{equation}
    Y^\star\,\sigma^\star\,\tilde{\mu}_0^\star
    \,\tilde{\mu}_1^\star\,\tilde{\mu}_2^\star < 0.
  \end{equation}
  Equations~\eqref{eq:Y_formula}
  and~\eqref{eq:det_L_identity_viscosity} give
  \begin{equation}
    Y^\star = -\frac{4\,m^\star}{\nu_0^\star\,\nu_1^\star\,\nu_2^\star},
  \end{equation}
  so that
  \begin{equation}
    -\sigma^\star\,m^\star\,
    \frac{\tilde{\mu}_0^\star\,\tilde{\mu}_1^\star\,\tilde{\mu}_2^\star
    }{\nu_0^\star\,\nu_1^\star\,\nu_2^\star} < 0.
  \end{equation}
  Since $\mP_i^\star=-\nu_i^\star\,\tilde{\mu}_i^\star > 0$,
  each of the three factors $\tilde{\mu}_i^\star/\nu_i^\star$ is negative,
  so $\sigma^\star\,m^\star < 0$.
\end{proof}

\subsection{Viscosity matrix perturbation}
As noted in Prop.~\ref{prop:SS_Case_I_has_distinct_active},
$\mP^\star(\varphi) > 0$ for all $\varphi \in \Rset$
because $F^\star$ belongs to Case~I.
Therefore,
\begin{equation}
  \inf\{\,\mP(\varphi) \,:\, \varphi \in
  [\varphi_{\mathrm{ex}}, \varphi_{\mathrm{ex}} + \pi]\,\} > 0
\end{equation}
at $(F^\star, B^\star)$.
Also, Cor.~\ref{cor:identity_viscosity_assumptions}
implies that
\begin{equation}
  m \ne 0
  \quad \text{and} \quad
  \Delta \mu^B > 0
\end{equation}
at $(F^\star, B^\star)$.
By continuity,
there exists an open neighborhood $\scU^\star \subset \scF \times \scB$
of $(F^\star, B^\star)$
throughout which these inequalities hold and $B$ is parabolic.
We now invoke the implicit function theorem to construct
the viscosity angles as functions of $(F, B)$.

\begin{lemma}
  \label{lem:IFT}
  Let $I_0^\star$, $I_1^\star$, and $I_2^\star$ be disjoint open intervals
  containing $\varphi_0^\star$, $\varphi_1^\star$, $\varphi_2^\star$,
  respectively,
  and contained in $(\varphi_{\mathrm{ex}}, \varphi_{\mathrm{ex}} + \pi)$.
  There exist an open neighborhood $\scU \subseteq \scU^\star$
  of $(F^\star, B^\star)$,
  open intervals $I_i \subseteq I_i^\star$,
  and unique smooth maps $\hat{\varphi}_i : \scU \to I_i$
  with $\hat{\varphi}_i(F^\star, B^\star) = \varphi_i^\star$
  for $i = 0$, $1$, $2$
  such that:
  for every $(F, B) \in \scU$
  and for $i = 0$, $1$, $2$,
  an angle $\varphi \in I_i$
  is a viscosity angle for $(F, B)$
  if and only if
  \begin{equation}
    \varphi = \hat{\varphi}_i(F, B).
  \end{equation}
\end{lemma}

\begin{proof}
  Define $\Phi : I_0^\star \times I_1^\star \times I_2^\star
  \times \scU^\star \to \Rset^3$ by
  \begin{equation}
    \Phi : \bigl(\varphi_0, \varphi_1, \varphi_2, (F, B)\bigr) \mapsto
    \bigl(\mu^B(\varphi_0), \mu^B(\varphi_1), \mu^B(\varphi_2)\bigr).
  \end{equation}
  Then
  $\Phi\bigl(\varphi_0^\star, \varphi_1^\star,
  \varphi_2^\star, (F^\star, B^\star)\bigr) = (0, 0, 0)$
  and
  \begin{equation}
    D_{\varphi_0, \varphi_1, \varphi_2}
    \Phi\bigl(\varphi_0^\star, \varphi_1^\star,
    \varphi_2^\star, (F^\star, B^\star)\bigr)
    = \diag\bigl((\mu_\varphi)_0^\star,
    (\mu_\varphi)_1^\star, (\mu_\varphi)_2^\star\bigr)
  \end{equation}
  is invertible
  because the roots of $\mu$ are distinct.
  The result follows from the implicit function theorem.
\end{proof}

In quantities that depend on viscosity angles
we set $\varphi_i = \hat{\varphi}_i(F, B)$ for $i = 0$, $1$, $2$.
Any quantity depending continuously on
$(F, B, \varphi_0, \varphi_1, \varphi_2)$
becomes a continuous function of $(F, B)$ after this substitution.
For instance,
because $\det L^\star \ne 0$ by Lemma~\ref{lem:det_L},
we can assume (after possibly shrinking $\scU$)
that
\begin{equation}
  \det L \ne 0
\end{equation}
for all $(F, B) \in \scU$.
Similarly,
by inequality~\eqref{eq:oriented_identity_cycle_sign},
we can assume that
\begin{equation}
  \rho_i\,\tilde{\mu}_i^B < 0
\end{equation}
for $i = 0$, $1$, $2$ throughout $\scU$.

\begin{lemma}
  \label{lem:mu_i_positivity}
  After possibly shrinking $\scU$, the set
  \begin{equation}
    \scU\,{}' := \{\,(F,B) \in \scU \,:\,
    \text{$(\sgn m)\,\ell_i\,B\,r_i < 0$ for $i = 0$, $1$, $2$}\,\}
    \label{eq:U_prime}
  \end{equation}
  is a nonempty open subset of $\scU$.
  Moreover, throughout $\scU\,{}'$,
  \begin{equation}
    \mu_i \ne 0
    \quad \text{and} \quad
    c_i > 0
    \quad \text{for $i = 0$, $1$, $2$.}
  \end{equation}
\end{lemma}

\begin{proof}
  By Lemma~\ref{lem:sigma_m_negative}
  and continuity,
  after possibly shrinking $\scU$,
  \begin{equation}
    \sigma\,m < 0
    \label{eq:sigma_m_negative_nearby}
  \end{equation}
  throughout $\scU$.
  At $(F^\star,B^\star)$,
  Eq.~\eqref{eq:mu^B_ij_identity}
  gives
  $\mu_{ij}^\star = \nu_i^\star\,\sigma_{ij}^\star$.
  Therefore,
  \begin{equation}
    \frac{\sigma_{i,i+1}^\star\,\mu_{i,i+2}^\star
    - \sigma_{i+2,i}^\star\,\mu_{i,i+1}^\star}
    {\sigma_{i+1,i+2}^\star\,\tilde{\mu}_i^\star}
    = \frac{2\,\sigma^\star\,\mP_i^\star}
    {(\sigma_{i+1,i+2}^\star)^2\,(\tilde{\mu}_i^\star)^2}.
  \end{equation}
  Note that $\tilde{\mu}_i^B \ne 0$ throughout $\scU$ because
  $\mP_i = -(\det B)\,\nu_i^B\,\tilde{\mu}_i^B > 0$.
  Thus, after possibly shrinking $\scU$ again
  so that the numerator does not vanish,
  \begin{equation}
    \sgn \frac{\sigma_{i,i+1}\,\mu_{i,i+2} - \sigma_{i+2,i}\,\mu_{i,i+1}}
    {\sigma_{i+1,i+2}\,\tilde{\mu}_i^B} = \sgn \sigma
    \label{eq:c_i_numerator_sign}
  \end{equation}
  throughout $\scU$.
  As $\ell_i\,B\,r_i \ne 0$,
  identity~\eqref{eq:mu_i_identity}
  says $\mu_i = (\ell_i\,B\,r_i)\,\tilde{\mu}^B_i \ne 0$,
  and definition~\eqref{eq:c_i}
  implies that
  \begin{equation}
    c_i = \frac{\sigma_{i,i+1}\,\mu_{i,i+2} - \sigma_{i+2,i}\,\mu_{i,i+1}}
    {\sigma_{i+1,i+2}\,\tilde{\mu}_i^B}\,\frac{1}{\ell_i\,B\,r_i}.
  \end{equation}
  For $(F,B) \in \scU\,{}'$,
  inequality~\eqref{eq:sigma_m_negative_nearby}
  and definition~\eqref{eq:U_prime}
  imply that $\sigma$ and $\ell_i\,B\,r_i$ have the same sign.
  Hence, Eq.~\eqref{eq:c_i_numerator_sign}
  implies that $c_i > 0$.

  It remains to show that $\scU\,{}'$ is nonempty.
  Set
  \begin{equation}
    J :=
    \begin{pmatrix}
      0 & -1 \\
      1 & 0
    \end{pmatrix}
    \quad \text{and} \quad
    B(\eta)^{-1} := I + \eta\,J.
    \label{eq:rotation}
  \end{equation}
  For sufficiently small $\eta$, $\bigl(F^\star,B(\eta)\bigr) \in \scU$.
  Moreover,
  $B(\eta) = (1 + \eta^2)^{-1}\,(I - \eta\,J)$ and
  \begin{equation}
    \ell(\varphi)\,B(\eta)\,r(\varphi) = \frac{-\eta}{1 + \eta^2}
  \end{equation}
  for every $\varphi$.
  If $\eta$ is sufficiently small with $\sgn\eta = \sgn m^\star$,
  then $\bigl(F^\star, B(\eta)\bigr) \in \scU\,{}'$.
  Thus, the open set $\scU\,{}'$ is nonempty.
\end{proof}

\subsection{Perturbation criterion}
Equations~\eqref{eq:c_i}
and~\eqref{eq:b_i_simplified}
give
\begin{align}
  c_i^{-1} &=
  \frac{\sigma_{i+1,i+2}\,\mu_i}
  {\sigma_{i,i+1}\,\mu_{i,i+2} - \sigma_{i+2,i}\,\mu_{i,i+1}},
  \label{eq:c_i_inverse} \\
  \frac{b_i}{c_i}
  &= \frac{2\,\sigma\,\mP_i}
  {\sigma_{i,i+1}\,\mu_{i,i+2} - \sigma_{i+2,i}\,\mu_{i,i+1}}.
  \label{eq:b_i_over_c_i}
\end{align}
At $(F^\star, B^\star)$,
Eq.~\eqref{eq:mu^B_ij_identity}
says
\begin{equation}
  \sigma_{i,i+1}^\star\,\mu_{i,i+2}^\star
  - \sigma_{i+2,i}^\star\,\mu_{i,i+1}^\star
  = 2\,\nu_i^\star\,\sigma_{i,i+1}^\star\,\sigma_{i,i+2}^\star \ne 0.
\end{equation}
Consequently,
as $(F,B) \to (F^\star,B^\star)$ through $\scU\,{}'$,
\begin{align}
  c_i^{-1} &\toarrow{} 0,
  \label{eq:c_i_inverse_limit} \\
  \frac{b_i}{c_i} &\toarrow{} \sigma_{i+1,i+2}^\star\,\tilde{\mu}_i^\star.
  \label{eq:b_i_over_c_i_limit}
\end{align}
The second limit follows from
$\mP_i^\star=-\nu_i^\star\,\tilde{\mu}_i^\star$.
Moreover,
inequality~\eqref{eq:oriented_identity_cycle_sign}
and $\rho_i^\star=Y^\star\,\sigma_{i+1,i+2}^\star$ imply
\begin{equation}
  Y^\star\,\sigma_{i+1,i+2}^\star\,\tilde{\mu}_i^\star < 0
  \label{eq:Y_b_over_c_limit_negative}
\end{equation}
for $i=0$, $1$, $2$.

\begin{lemma}
  \label{lem:speed_ordering_near_identity}
  There exists a nonempty open subset $\scU\,{}'' \subset \scU\,{}'$,
  with $(F^\star, B^\star) \in \overline{\scU\,{}''}$,
  on which Assumption~\textup{\ref{assumption:speed_ordering}}
  holds.
\end{lemma}

\begin{proof}
  Since $c_i > 0$ throughout $\scU\,{}'$ and
  $c_i^{-1} \to 0$ as
  $(F,B) \to (F^\star,B^\star)$ through $\scU\,{}'$,
  definitions~\eqref{eq:chi}
  and~\eqref{eq:Lambda_s}
  give
  \begin{align}
    \chi &= c_0\,c_1\,c_2\,[1 + o(1)], \\
    \Lambda_s &= (c_0\,c_1\,c_2)^{-1}\,[1 + o(1)].
  \end{align}
  By Eqs.~\eqref{eq:b_i_over_c_i_limit}
  and~\eqref{eq:Y_b_over_c_limit_negative},
  the three quantities $b_i/c_i$ have the same sign
  sufficiently near $(F^\star,B^\star)$ in $\scU\,{}'$,
  and
  \begin{equation}
    Y\,\frac{b_i}{c_i} < 0
  \end{equation}
  for $i = 0$, $1$, $2$.
  Moreover,
  \begin{align}
    \frac{b_1\,(1 - c_0\,\Lambda_s)}
    {b_0\,(c_1 + \Lambda_s)}
    &=
    (b_1/c_1)\,(b_0/c_0)^{-1}\,c_0^{-1}\,[1 + o(1)], \\
    \frac{b_2\,\Lambda_s\,(1 + c_0\,c_1)}
    {b_1\,(1 - c_0\,\Lambda_s)}
    &=
    (b_2/c_2)\,(b_1/c_1)^{-1}\,c_1^{-1}\,[1 + o(1)], \\
    \frac{b_0\,\Lambda_s\,(c_1 + \Lambda_s)}
    {b_2\,\Lambda_s\,(1 + c_0\,c_1)}
    &=
    (b_0/c_0)\,(b_2/c_2)^{-1}\,c_2^{-1}\,[1 + o(1)].
  \end{align}
  Each of these ratios is positive and tends to zero as
  $(F,B) \to (F^\star,B^\star)$ through $\scU\,{}'$.
  Also,
  \begin{equation}
    Y\,b_2\,\Lambda_s\,(1 + c_0\,c_1)
    =
    Y\,(b_2/c_2)\,[1 + o(1)]
    \longrightarrow
    Y^\star\,\sigma_{20}^\star\,\tilde{\mu}_2^\star < 0.
  \end{equation}
  Hence, there exists an open neighborhood $\mV$
  of $(F^\star,B^\star)$ such that
  the three ratios lie in $(0,1)$ and
  \begin{equation}
    Y\,b_2\,\Lambda_s\,(1 + c_0\,c_1) < 0
  \end{equation}
  throughout $\scU\,{}' \cap \mV$.
  Set
  \begin{equation}
    \scU\,{}'' := \scU\,{}' \cap \mV.
  \end{equation}
  This set is open and nonempty,
  since the proof of Lemma~\ref{lem:mu_i_positivity}
  gives points of $\scU\,{}'$ arbitrarily close to
  $(F^\star,B^\star)$.
  The three ratio inequalities then imply
  \begin{equation}
    Y\,b_0\,(c_1 + \Lambda_s) < Y\,b_1\,(1 - c_0\,\Lambda_s)
    < Y\,b_2\,\Lambda_s\,(1 + c_0\,c_1)
    < Y\,b_0\,\Lambda_s\,(c_1 + \Lambda_s) < 0,
  \end{equation}
  which is Assumption~\ref{assumption:speed_ordering}.
\end{proof}

\subsection{Proof of Theorem~\ref{th:main}}

\begin{proof}[Proof of Theorem~\textup{\ref{th:main}}]
  The set $\scU\,{}''$ is a nonempty open subset
  of the space $\scF \times \scB$ of quadratic models.
  By construction,
  all assumptions of Theorem~\ref{th:shock_sequence}
  hold throughout $\scU\,{}''$.
  Therefore, every model in $\scU\,{}''$
  has a heteroclinic cycle with three distinct strictly hyperbolic vertices
  and a convergent sequence of under-compressive shock waves
  whose speeds increase to the common speed $s_\star$
  of the heteroclinic cycle.

  Let $\Gamma^n_0$ be the closure of the connecting orbit
  from $U^n_a$ to $U^n_b$,
  which is a closed line segment,
  and let $\Gamma_0$ be the closure of the connecting orbit
  from $U_a$ to $U_b$.
  The convergences~\eqref{eq:convergence}
  $U^n_a \to U_a$ and $U^n_b \to U_b$ imply that
  the sequence of sets $\{\Gamma^n_0\}_{n=0}^\infty$
  converges in the Hausdorff metric $d_H$ to $\Gamma_0$,
  \ie $d_H(\Gamma^n_0, \Gamma_0) \to 0$ as $n \to \infty$.
  Similarly,
  $\Gamma^n_1$ from $U^n_b$ to $U^n_c$ converges to
  $\Gamma_1$ from $U_b$ to $U_c$,
  and $\Gamma^n_2$ from $U^n_c$ to $U^{n+1}_a$ converges to
  $\Gamma_2$ from $U_c$ to $U_a$.
  Consequently, the sequence $\{ T^n \}_{n=0}^\infty$
  of nearly closed triangles
  $T^n := \Gamma^n_0 \cup \Gamma^n_1 \cup \Gamma^n_2$
  converges in the Hausdorff metric to
  $T := \Gamma_0 \cup \Gamma_1 \cup \Gamma_2$
  because $d_H(T^n, T) \le \max_{i=0,1,2} d_H(\Gamma^n_i, \Gamma_i)$.

  Proposition~\ref{prop:exotic_discontinuity}
  gives a bounded self-similar weak solution $U$ satisfying
  \begin{equation}
    \Aessim^-(U, s_\star) = \{\,U_a, U_b, U_c\,\}
    \quad \text{and} \quad
    \Aessim^+(U, s_\star) = \{\,U_a\,\}.
  \end{equation}
  In particular,
  $U$ has an exotic discontinuity at $s_\star$
  and infinite total variation in every neighborhood of $s_\star$.
\end{proof}

\subsection{Example}
The solution depicted in Figs.~\ref{fig:u_v}
and~\ref{fig:u_xi}
was constructed for the flux $F^\star = F_{a,b,c}$
with $(a, b, c) = (-1, 0, 1)$
and the viscosity matrix $B(\eta)$ given by Eq.~\eqref{eq:rotation}
with $\eta = 5$.
For this model,
all hypotheses of Theorem~\ref{th:shock_sequence}
are satisfied;
in particular,
$c_i=\sqrt3/5$ and $b_i=3\sqrt{26}/10$ for $i = 0$, $1$, $2$,
while $Y=-4\sqrt{26}$ and $\Lambda_s \approx 0.5963$.
The right state is $U_a \approx (4.5072880, -9.1479153)^T$,
and the left state $U_a^0 \approx (1.0078615, -2.8532718)^T$
is given by Eq.~\eqref{eq:kappa_Ua0}
with $\omega \approx 0.22796944$.

\section{Conclusion}
\label{sec:Conclusion}

We have constructed,
for a nonempty open set of quadratic models $(F, B)$,
a sequence of jump discontinuities~\eqref{eq:jump_sequence}
with end states in the strictly hyperbolic region,
each satisfying the Rankine--Hugoniot condition~\eqref{eq:RH}
and the straight connecting orbit condition~\eqref{eq:straight},
together with a speed ordering condition~\eqref{eq:speed_ordering_condition}.
The $L^\infty$ function $U$
containing these under-compressive shock waves for $\xi < s_\star$
and set to $U_a$ for $\xi > s_\star$
is a weak solution with a discontinuity at $s_\star$
such that $\Aessim^-(U, s_\star) = \{\,U_a, U_b, U_c\,\}$
and $\Aessim^+(U, s_\star) = \{\,U_a\,\}$.
This solution has infinite total variation
in every neighborhood of $s_\star$.

The exotic discontinuity is a combination of
the trivial ``jump'' from $U_a$ to $U_a$,
the R-H jump from $U_c$ to $U_a$
(which has an orbit leading from $U_c$ to $U_a$), and
the R-H jump from $U_b$ to $U_a$
(which has an orbit leading from $U_b$ to $U_c$
followed by another orbit from $U_c$ to $U_a$).
This observation suggests a generalized notion of admissibility
based on heteroclinic chains.

However,
existence of a traveling wave for individual discontinuities
does not guarantee that a solution involving
multiple discontinuities, let alone a converging sequence of discontinuities,
is the limit as $\varepsilon \decr 0$ of a solution of
the parabolic system~\eqref{eq:parabolic}.
Whether the solution constructed here arises as a vanishing-viscosity
limit of solutions of~\eqref{eq:parabolic} remains an open problem.

\section*{Declaration of generative AI use}

During the preparation of this manuscript,
the authors used ChatGPT,
a generative AI tool developed by OpenAI,
for assistance with language editing,
critical review of the mathematical exposition,
and preparation of the numerical illustrations.
The authors reviewed and revised all AI-assisted output
and take full responsibility for the content of this manuscript.

\bibliographystyle{amsplain}
\bibliography{biblio}

\end{document}